\documentclass[11pt,a4paper]{article}
\usepackage[margin=26mm]{geometry}
\usepackage[T1,OT1]{fontenc}
\usepackage{amsmath,amssymb,amsthm,booktabs,microtype,hyperref,mathtools,listings,caption,textcomp}
\hypersetup{colorlinks=true,linkcolor=blue,citecolor=blue,urlcolor=blue,pdftitle={Asymptotic popularities of consecutive patterns in permutations},pdfauthor={Igor Kleiner},pdfsubject={Consecutive pattern avoidance and asymptotic frequencies},pdfkeywords={consecutive patterns, permutation avoidance, transfer operators, large deviations}}
\newtheorem{theorem}{Theorem}
\newtheorem{proposition}[theorem]{Proposition}
\newtheorem{lemma}[theorem]{Lemma}
\newcommand{\Av}{\operatorname{Av}}
\newcommand{\E}{\mathbb E}
\newcommand{\Prob}{\mathbb P}
\numberwithin{equation}{section}
\title{Asymptotic popularities of consecutive patterns in permutations}
\author{Igor Kleiner\\[4pt]
\small Technion -- Israel Institute of Technology, Haifa, Israel\\
\small HIT -- Holon Institute of Technology, Holon, Israel\\
\small\href{mailto:igkleiner@gmail.com}{igkleiner@gmail.com}\qquad\href{https://orcid.org/0000-0002-8361-8505}{ORCID 0000-0002-8361-8505}}
\date{3 January 2027}
\begin{document}
\maketitle
\begin{abstract}
We determine the typical number of consecutive decreasing triples to within a vanishing relative error in a class where almost every permutation contains at least one but their limiting frequency is zero. For a uniform permutation avoiding the consecutive patterns $123,132,312$, we prove that the number of decreasing triples, multiplied by $\log n/n$, converges to one in every fixed $L^q$, $q>0$. We obtain a large deviation principle with speed $n$ and rate $(x-1-\log x)/2$ for $x>0$, infinite otherwise.

For the other four classes singled out by Hassler and Kirgizov, limiting mean frequencies leave the dimension of the fluctuations undetermined. The limiting Gaussian covariance has rank one for avoidance of $123,231,312$ and rank two in the other three classes. For a single forbidden triple the rank is three. For $s$ allowed orders of length $m$, the rank is $s-(m-1)!$ if any two disjoint tuples of $m-1$ distinct real values can be joined in a fixed number of steps. Under the same hypothesis we prove a local limit theorem in suitable integer coordinates. The proof realizes balanced differences of pattern counts by replacements with common endpoints. An explicit parity correction illustrates why the choice of coordinates matters.
\end{abstract}
\noindent\textbf{Keywords:} consecutive patterns, covariance rank, local limits, large deviations.\\
\textbf{MSC 2020:} Primary 05A05, 05A15. Secondary 60F05, 60F10, 47G10.

\section{Introduction}
Choose a permutation uniformly among those in which every three consecutive entries have relative order $213$, $231$ or $321$. How many decreasing triples does it contain? In $463215$, for example, the four windows have orders $231,321,321,213$. If $X_n$ counts decreasing windows in a random permutation of length $n\ge3$, a uniformly chosen window is decreasing with probability $\E X_n/(n-2)$.

Hassler and Kirgizov \cite[Sec.~5]{HK2026} singled out this class and four others because their numerical data converged too slowly to suggest the limiting frequencies. Here the limit is zero, as also obtained in parallel work \cite{Schubr,EP}. This says only that $\E X_n=o(n)$. Yet just two permutations at each length $n\ge2$ have no decreasing triple \cite[Class~1]{HK2026}. We prove that $X_n/(n/\log n)$ tends to one in probability and in mean. Thus the window probability decays only as $1/\log n$.

In the other four classes the permitted counts have linear means. In how many directions do they fluctuate? Their sum is $n-2$, and peaks and valleys alternate, so their numbers differ by at most one. We prove that these two constraints exhaust the directions of bounded variance. For a single forbidden triple, the five counts fluctuate in exactly three dimensions on the $\sqrt n$ scale.

\subsection{Two counting arguments}
In the first class every ascent (an increase between neighbors) is isolated. Except at the two ends, an ascent accounts for two windows that are not decreasing. If $H$ is the number of ascents, then $|X_n-(n-2H)|\le2$. We refine a recurrence of Kitaev \cite{K2003} by the deficit $n-2H$. For the upper bound we sum over all ways of removing successive terminal blocks. For the lower bound we keep just one way, spreading the ascents as evenly as possible over the blocks. The bounds agree on the exponential scale. They locate the typical deficit and give the cost of deviations from it.

For the second problem we compare two words of the same length. If their first and last two entries agree, we can replace one by the other without disturbing the windows outside the block. If a linear combination of the counts changes, a uniform lower bound on the chance of each alternative at many disjoint sites forces linear variance. The difficulty is that a walk through orders of successive windows specifies only relative ranks. Two walks returning to the same order need not return to the same real values. We join them to common endpoints and realize every integer difference preserving both the total and the turn balance. This also controls point probabilities. For example, under avoidance of $123,231,312$, the probability of exactly $j$ decreasing triples has a Gaussian approximation with the extra factor
\[
 1+(-1)^{j-n}(4/\pi-1)^2 .
\]
The factor survives even though the boundary terms disappear in the central limit theorem. This argument requires the endpoint connections specified in Section~\ref{sec:covariance-rank}. The first class does not have them.

\subsection{Notation and questions}

For $n\ge1$, let $[n]=\{1,\ldots,n\}$ and let $S_n$ be the set of permutations of $[n]$, written as words $w=w_1\cdots w_n$. Let $S_0$ consist of the empty word. For a tuple $x$ of $m$ distinct real numbers, write $\operatorname{st}(x)$ for the permutation of $[m]$ obtained by replacing its entries by their ranks. For example, $\operatorname{st}(4,6,3)=231$. A consecutive occurrence of $p\in S_m$ in $w\in S_n$ is an index $i$ such that $\operatorname{st}(w_i,\ldots,w_{i+m-1})=p$. With $\mathbf1_E$ denoting the indicator of a condition $E$, put
\[
N_p(w)=\sum_{i=1}^{n-m+1}\mathbf1_{\{\operatorname{st}(w_i,\ldots,w_{i+m-1})=p\}},
\]
where the sum is empty if $n<m$. Thus $N_{321}(463215)=2$. Throughout, occurrences and avoidance refer to consecutive patterns.

Given $B\subseteq S_m$, let $A_n(B)=\Av_n(B)$ be the set of permutations avoiding every pattern in $B$, and set
\[
a_n(B)=|A_n(B)|,\qquad M_{n,p}(B)=\sum_{w\in A_n(B)}N_p(w).
\]
We consider forbidden sets for which $a_n(B)>0$ for arbitrarily large $n$. Since taking a prefix preserves avoidance, this implies $a_n(B)>0$ for every $n$. Let $W_n$ be uniformly distributed on $A_n(B)$ and put $e_{n,p}(B)=\E N_p(W_n)=M_{n,p}(B)/a_n(B)$. Following \cite{HK2026}, define the asymptotic popularity by
\[
L(B,p)=\lim_{n\to\infty}\frac{e_{n,p}(B)}{n},
\]
provided that the limit exists. For fixed $m$, replacing the denominator $n$ by $n-m+1$ does not change the limit. With the latter normalization the finite ratio is the probability of finding $p$ in a uniformly chosen window of $W_n$. A zero limit forces $N_p(W_n)/n\to0$ in probability by Markov's inequality but gives no finer scale. In general a mean limit alone need not imply concentration. When $B$ is understood, we write $a_n$, $e_{n,p}$ and $L_p$.

A position $1\le i<n$ is an ascent if $w_i<w_{i+1}$ and a descent otherwise. Reversal sends $w_1\cdots w_n$ to $w_n\cdots w_1$, and complementation replaces each entry $w_i$ by $n+1-w_i$. Write $R$ and $C$ for these operations, and $RC$ for their composition. Both carry occurrences to occurrences of the correspondingly transformed pattern. All logarithms are natural.

We return in Section~\ref{sec:counterexample} to the distinction between a window and the whole permutation. Conjecture~5.1 of \cite{HK2026} asks whether forbidding a pattern of limiting frequency zero leaves every other limiting frequency unchanged. This is a question about conditioning on having no occurrences, which can be an exceptionally unlikely event.
\subsection{Results and proof strategy}
Hassler and Kirgizov \cite[Table~1]{HK2026} classify forbidden sets containing two, three or four triples, up to reversal and complementation. Five rows were left open in their published table. We retain their class numbers: Classes 10 and 12 avoid $\{123,132,312\}$ and $\{123,231,312\}$, respectively; Classes 13, 14 and 15 avoid $\{123,231\}$, $\{213,231\}$ and $\{132,213\}$. We determine the limiting popularities for these five classes, including the previously reported Class 12 values. Table~\ref{tab:main} summarizes the results. Here $\mu=1/2-2/\pi^2$, a dash denotes a forbidden pattern, and the decimals for Classes 13--15 are rounded from the rational intervals in Section~\ref{sec:cert}.

\begin{table}[htbp]
\centering\small
\caption{Limiting popularities in the five classes of \cite[Table~1]{HK2026}.}
\label{tab:main}
\begin{tabular}{crrrrrr}\toprule
Class & $123$ & $132$ & $213$ & $231$ & $312$ & $321$\\\midrule
10 & -- & -- & $1/2$ & $1/2$ & -- & $0$\\
12 & -- & $\mu$ & $\mu$ & -- & -- & $4/\pi^2$\\
13 & -- & .3272966174 & .2549184475 & -- & .0723781699 & .3454067652\\
14 & .2717806522 & .2282193478 & -- & -- & .2282193478 & .2717806522\\
15 & .3982843575 & -- & -- & .2691777691 & .2691777691 & .0633601042\\\bottomrule
\end{tabular}
\par\smallskip\raggedright The Class 12 limits were previously reported by Yonezu \cite{Yonezu2026}.
\end{table}

Theorem~\ref{thm:10} gives the logarithmic enumeration and large deviations in Class~10. There the unweighted transfer operator has spectral radius zero. In Classes 12--15 its spectral radius is positive. Proposition~\ref{prop:spectral} gives each expected count as a linear term plus a constant and an exponentially small error. Thus successive differences converge exponentially even when division by $n$ leaves a correction of order $1/n$.

Theorem~\ref{thm:clt} gives joint Gaussian limits. Theorems~\ref{thm:lattice} and~\ref{thm:covariance-rank} determine the covariance ranks and give local limits, including the six singleton forbidden sets. For windows of length $m$ with $s$ permitted orders and the stated bridge condition, the rank is $s-(m-1)!$. We compute the Class 12 covariance and its parity effect in Theorem~\ref{thm:12pressure} and Proposition~\ref{prop:parity}, and a Class 13 variance in Proposition~\ref{prop:13variance}. The classification also leads to a simple construction disproving the deletion conjecture for each $m\ge4$ (Theorem~\ref{thm:counter}).
\subsection{Related work and organization}
For background on consecutive pattern avoidance, see Elizalde's survey \cite{ElizaldeSurvey}. The possibility of a permitted pattern having zero limiting popularity was observed for the increasing triple in faro permutations by Baril, Burstein and Kirgizov \cite[Remark~3.8]{BBK2021}; a faro permutation has increasing odd-position and increasing even-position subsequences. Hassler and Kirgizov \cite{HK2026} subsequently studied popularities for classes avoiding at least two triples.

Kitaev \cite{K2003} and Kitaev and Mansour \cite{KM2005a,KM2005b} obtained enumeration recurrences and generating functions for several of the classes considered here. Elizalde and Noy \cite[Thm.~5.1]{EN2003} give a differential system for Class 13, and \cite{EN2012} develops the cluster method. Aldred, Atkinson and McCaughan \cite[Secs.~3.1--3.2]{AAM2010} give rank recurrences and growth-rate computations for symmetry-equivalent forms of Classes 14 and 15. Related probabilistic approaches include Perarnau's enumeration bounds \cite{Perarnau2013} and Borga's Gaussian limits for families encoded by generating trees \cite{Borga2021}.

Our operator framework is that of Ehrenborg, Kitaev and Perry \cite{EKP2011} and its weighted extensions \cite{EJ2012,E2014}. We verify the hypotheses needed in the present classes and evaluate the resulting fluctuation parameters. The cyclic trace identity of Ehrenborg \cite{E2016}, together with Fredholm determinant theory, gives the alternative characteristic function in Appendix~\ref{sec:det}; see also \cite{E2024}. The Class 12 mean values and exact finite totals were reported by Yonezu \cite{Yonezu2026}. We retain their attribution and include a circular-spacings derivation before computing the weighted pressure and covariance.

The repository maintained by Blair \cite{Blair2026} contains a formalized counterexample of length five to Conjecture 5.1 of \cite{HK2026} and cites an earlier public post by @artunaratian \cite{Artun2026}. We have not independently retrieved the original post. Our construction in Section~\ref{sec:counterexample} gives counterexamples of every length at least four, and the completed classification for length three establishes minimality. We do not claim the first counterexample or the first example of length four.

\paragraph{Relation to parallel work.}
The preprint of 28 November 2026 on Zenodo \cite{earlier} gives all five mean profiles. In its numbering, Theorem~5 gives the $n/\log n$ scale and large deviations in Class~10, Theorems~13--15 give Gaussian limits and the ranks in Classes 12--15, and Theorems~17--18 treat deletion. For a single forbidden triple, that preprint gives a Gaussian limit. Here we prove that its covariance has rank three. We also prove a general rank and local limit theorem using replacements with common endpoints and derive the parity correction in Proposition~\ref{prop:parity}.

Schubr's first two editions appeared on 1 December. His fourth edition \cite{Schubr} gives the five profiles and the single-forbidden-pattern profiles. In Class 10 his Theorem~2.1 gives an $O(\log\log n/\log n)$ error in the normalized means. The anonymous preprint \cite[Sec.~4]{EP}, released on 2 December, also gives the Class 10 limits and discusses numerical evidence for the $n/\log n$ scale. Its tiling parameter corresponds to our ascent deficit. It gives a related positive-kernel argument for means and proves the length-three deletion result. Theorem~\ref{thm:10} below gives the sharp constant, moment convergence and the rate function. For Class 13 the mean integrals also occur in \cite[Theorem~1.2]{Schubr}. For Classes 14 and 15 the cyclic determinant and Bernstein bounds have counterparts in \cite[Sec.~6]{Schubr}. We include the calculations to make the subsequent variance formulas and numerical enclosures reproducible.

The overlap graph of Borga and Penagui\~ao \cite{BP} gives the dimension of a cycle polytope. A dimension alone does not imply a linear lower bound on variance under the permutation law. The cycle test for finite transducers \cite[Theorem~3.1 in the arXiv version]{HKW} gives a related characterization of bounded variance. Here two real tuples with the same order can admit different volumes of continuations. Theorem~\ref{thm:lattice} uses those volumes to pass from integer walks to fluctuations. Its Fourier argument follows the spectral approach to local limits \cite{HP}.

\paragraph{Organization.} Section~\ref{sec:10} treats Class 10. Sections~\ref{sec:spectral}--\ref{sec:covariance-rank} establish the operator and fluctuation results; Sections~\ref{sec:12} and~\ref{sec:13integral} give the explicit Class 12 and 13 calculations. Sections~\ref{sec:cert}--\ref{sec:counterexample} give certificates, the remaining length-three cases and the deletion argument. Appendices~\ref{sec:det}--\ref{sec:15bessel} contain the characteristic-function constructions. The rank recurrence and the complete rational-certificate program are printed in Appendices~\ref{app:computation} and~\ref{app:certcode}.

\section{Class 10: the logarithmic scale of decreasing triples}
\label{sec:10}
In Class 10 the only permitted triples are $213,231,321$. We show that decreasing triples have typical count $n/\log n$ and quantify deviations from this scale. Two consecutive ascents would form $123$, so ascents must be isolated. Except at the ends of a permutation, each ascent contributes one occurrence of $213$ and one of $231$; the remaining triples are decreasing. Thus the decreasing-triple count is determined, up to two endpoint terms, by how far the ascent count lies below $n/2$. We refine Kitaev's enumeration recurrence \cite{K2003} by this ascent count.

Let $B=\{123,132,312\}$, $A_n=A_n(B)$ and $a_n=|A_n|$. Let $\pi_n=(\pi_{n,1},\ldots,\pi_{n,n})$ be uniform on $A_n$. Write $H_n$ for its number of ascents, that is, indices $i$ with $\pi_{n,i}<\pi_{n,i+1}$, and put $D_n=n-2H_n$. We call $D_n$ the ascent deficit. The reason for studying it is the exact relation $|N_{321}(\pi_n)-D_n|\le2$ for $n\ge2$: every isolated ascent contributes two turns except for possible endpoint losses. We prove the corresponding count identities below. In this section, $N_p$ abbreviates $N_p(\pi_n)$.

A sequence of real random variables $Y_n$ satisfies a large deviation principle with speed $n$ and a lower semicontinuous rate function $I:\mathbb R\to[0,\infty]$ if, for every open set $G$ and every closed set $F$ in $\mathbb R$,
\[
\liminf_{n\to\infty} n^{-1}\log\Prob(Y_n\in G)\ge-\inf_{x\in G}I(x),\qquad
\limsup_{n\to\infty} n^{-1}\log\Prob(Y_n\in F)\le-\inf_{x\in F}I(x).
\]
The rate function is good when all of its sublevel sets are compact. The enumeration and the large-deviation scale are given by the following theorem.

\begin{theorem}\label{thm:10}
The limiting popularities are $L(B,213)=L(B,231)=1/2$ and $L(B,321)=0$. As $n\to\infty$,
\begin{equation}\label{eq:count}
 \log a_n=\frac n2(\log n-\log\log n+\log 2-1)+O\!\left(\frac{n\log\log n}{\log n}\right).
\end{equation}
The variables $Y_n=D_n\log n/n$ satisfy a large deviation principle on $\mathbb R$ with speed $n$ and good rate function
\[
 I(x)=\begin{cases}(x-1-\log x)/2,&x>0,\\ +\infty,&x\le 0.\end{cases}
\]
Moreover $Y_n\to 1$ in probability and in $L^q$ for every fixed $q>0$ (i.e., $\E|Y_n-1|^q\to0$). The same assertions hold with $D_n$ replaced by $N_{321}$. In particular,
\begin{align*}
 \frac{\E N_{321}}{n}&=\frac1{\log n}+o((\log n)^{-1}),\\
 \frac{\E N_{213}}{n}=\frac12-\frac1{2\log n}&+o((\log n)^{-1}),\qquad
 \frac{\E N_{231}}{n}=\frac12-\frac1{2\log n}+o((\log n)^{-1}).
\end{align*}
\end{theorem}

\paragraph{Conditioning on no decreasing window.}
As in Class 1 of \cite[Sec.~2]{HK2026}, forbidding $321$ as well leaves exactly two permutations for each $n\ge2$. Indeed the comparisons alternate. In the two remaining window types $231$ and $213$, successive valleys decrease and successive peaks increase. The first peak exceeds the first valley, so every peak exceeds every valley. Each starting direction therefore fixes all ranks and both choices work. Thus $\Prob\{N_{321}=0\}=2/a_n$. By \eqref{eq:count} this probability decays faster than any fixed exponential, yet both remaining frequencies still tend to $1/2$.

\subsection{A refined terminal-block recurrence}
For nonnegative integers $h,d$, let $b_{h,d}$ count permutations in $A_{2h+d}$ having $h$ ascents. There are no adjacent ascents, so $d\ge0$. Delete the right endpoint of every ascent. Call the remaining entries valleys. They are decreasing: consecutive surviving entries were either descending neighbors or the endpoints of a permitted $231$ triple. Call each deleted entry a peak and attach it to its preceding valley; a peak at the final position need not be an interior local maximum. Thus the permutation has $h$ peaks and $h+d$ valleys, with at most one peak attached to each valley. In particular $d$ is the number of valleys with no attached peak.

For example, the permutation $463215$ from the introduction has valley sequence $4,3,2,1$; the peaks $6,5$ are attached to $4,1$, respectively. The last unattached valley is $2$. Its terminal block is $215$, and the preceding block $463$ standardizes to $231$. In this example $h=d=2$ and the terminal block contains one peak.

Within a run of consecutive valleys with attached peaks, the peaks increase. Indeed, the triple consisting of a peak, the next valley and the next peak must be $213$. If such a run follows an unattached valley, its first peak is greater than that unattached valley, again by $213$. A run starting at the first valley has first peak greater than that valley by definition.

When $d=0$, every valley has a peak. The valleys decrease and the peaks increase, so the first valley, which is larger than all later valleys, is smaller than the first peak, which is smaller than all later peaks. Thus the only possibility has all valleys smaller than all peaks and their orders fixed. This also includes the empty permutation when $h=0$.

For $d\ge1$, let $i$ be the number of valleys following the last unattached valley. These $i$ valleys all have attached peaks. These $i+1$ valleys are the $i+1$ smallest values: the preceding valleys are larger, any preceding peak exceeds its own valley, and all following peaks exceed the first valley of this terminal block. The terminal peaks increase, so choosing their $i$ values from the remaining $2h+d-i-1$ values determines the block. The prefix has $h-i$ ascents and deficit $d-1$.

Conversely, any such prefix on the unused values can be followed by the block: all prefix values exceed its valleys, the boundary is a descent, and the crossing triples, if present, are $231$ or $321$. The internal triples are allowed by construction. This proves the exact recurrence
\begin{equation}\label{eq:rec}
 b_{h,0}=1,\qquad b_{h,d}=\sum_{i=0}^h\binom{2h+d-i-1}{i}b_{h-i,d-1}\quad(d\ge1).
\end{equation}
Summing over $h$ recovers Kitaev's recurrence, with the even-length exceptional term coming from the $d=0$ permutation. More explicitly, $a_0=1$ and, for $n\ge1$,
\[
a_n=\mathbf1_{2\mid n}+\sum_{i=0}^{\lfloor(n-1)/2\rfloor}\binom{n-i-1}{i}a_{n-2i-1}.
\]

\subsection{Two-sided coefficient bounds}
\begin{lemma}\label{lem:bounds}
For $d\ge1$ and $h\ge0$, put $s=\lceil d/2\rceil$. Then
\begin{equation}\label{eq:10upper}
 b_{h,d}\le \binom{h+s}{s}(1+2d)^h.
\end{equation}
For $h\ge1$ and $r=\lceil h/d\rceil$, there is an absolute constant $C$ such that
\begin{equation}\label{eq:10lower}
 \log b_{h,d}\ge h\log(2d)-C\bigl(d\log(r+1)+r\log(h+1)+\log(h+1)\bigr).
\end{equation}
\end{lemma}
\begin{proof}
Expand \eqref{eq:rec} until the deficit reaches zero, after $d$ steps. At a step with $k$ remaining ascents, $e\le d$ remaining deficit and $i\le k$ removed ascents, the factor is $\binom{2k+e-i-1}{i}$. For $0\le j<i$,
\[
 2k+e-i-1-j\le 2(k+s-j),
\]
because $e\le2s$ and $j\le i-1$. Thus the factor is at most $2^i\binom{k+s}{i}$. Let $i_\ell$ be the number of ascents removed at step $\ell$. For a path with final ascent count $u$, the factorial ratios telescope, giving the bound
\[
 \frac{2^{h-u}(h+s)!}{(u+s)!\prod_{\ell=1}^d i_\ell!},\qquad \sum_{\ell=1}^d i_\ell=h-u.
\]
Summing over the paths with fixed $u$ using the multinomial theorem, then over $u$, gives
\[
 b_{h,d}\le\sum_{u=0}^h\binom{h+s}{h-u}(2d)^{h-u}
 \le\binom{h+s}{s}(1+2d)^h.
\]
Indeed
\[
\frac{\binom{h+s}{h-u}}{\binom{h+s}{s}\binom{h}{u}}
=\frac{s!u!}{(s+u)!}\le1.
\]
This gives the upper bound after summing the binomial expansion.

For the lower bound retain just one path with $u=0$, allocating the $h$ removed ascents into $d$ parts $i_\ell$ differing by at most one. Every part is at most $r$. For $k\ge i\ge1$, $e\ge1$ and $0\le j<i$,
\[
 \frac{2k+e-i-1-j}{2(k-j)}\ge1-\frac{i-j}{2(k-j)}\ge1-\frac{i}{2k}.
\]
Since $-\log(1-t)\le2t$ for $0\le t\le1/2$, the loss in the logarithm relative to $2^i\binom ki$ is at most $i^2/k$. Terms with $i=0$ have no loss. The removed indices at a step are $k-i+1,\ldots,k$, so $i/k\le\sum_{j=k-i+1}^k1/j$. These groups partition $1,\ldots,h$. The sum of $i/k$ over the steps is bounded by $\sum_{j=1}^h1/j\le1+\log h$, because $k$ decreases by $i$ at each step. Hence the retained product is at least
\[
 \frac{2^h h!}{\prod_\ell i_\ell!}\exp[-r(1+\log h)].
\]
The elementary Stirling estimate $\log j!=j\log j-j+O(\log(j+1))$ (with $0\log0=0$) gives
\[
 \log\frac{h!}{\prod_\ell i_\ell!}\ge h\log d-O(d\log(r+1)+\log(h+1)).
\]
Indeed $\sum i_\ell\log i_\ell\le h\log(h/d+1)$ and $h\log(1+d/h)\le d$. This proves \eqref{eq:10lower}.
\end{proof}

\subsection{Enumeration asymptotics and large deviations}
\begin{proof}[Proof of Theorem~\ref{thm:10}]
\emph{Local coefficient estimates.} Define $\ell=\log n$, $T_n=\frac n2(\ell-\log\ell+\log2-1)$. Only integers $d$ of the same parity as $n$, $0\le d\le n$, occur; write $h=(n-d)/2$. For $d\ell/n$ in any fixed compact subset of $(0,\infty)$, Lemma~\ref{lem:bounds} implies, uniformly,
\begin{equation}\label{eq:local}
 \log b_{h,d}=h\log(2d)+o(n)
 = T_n-n I(d\ell/n)+o(n).
\end{equation}
For the first equality, the upper binomial contributes $O(d\log(n/d+1))=o(n)$, and replacing $2d+1$ by $2d$ costs $O(h/d)=o(n)$. In the lower bound $r=O(\ell)$, $d=O(n/\ell)$ and $d\log(r+1)+r\log(h+1)=o(n)$. For the second equality insert $d=x n/\ell$ and expand:
\[
 h\log(2d)=\frac n2(\ell-\log\ell+\log 2+\log x-x)
 +\frac{nx}{2\ell}(\log\ell-\log2-\log x).
\]
The last term is $o(n)$ uniformly on compact subsets of $(0,\infty)$.

\emph{Uniform bounds and the enumeration asymptotic.} We need a uniform upper bound beyond compact ranges. Fix $C_0=4$ and consider $1\le d\le C_0 n\log\ell/\ell$. In \eqref{eq:10upper} the logarithm of the binomial is $o(n)$ uniformly, by the standard bound $\binom{m}{s}\le(em/s)^s$. More explicitly, $s=O(n\log\ell/\ell)$, $h+s\le n+1$, and $s\log(e(n+1)/s)$ is increasing for $s\le n+1$; its maximum on this range is $O(n(\log\ell)^2/\ell)=o(n)$. Define $x'=(d+1/2)\ell/n$. The identity
\[
 h\log(2d+1)=\frac n2\left(1-\frac{x'}{\ell}+\frac1{2n}\right)
       (\ell-\log\ell+\log 2+\log x')
\]
shows that
\begin{equation}\label{eq:uniform}
 \log b_{h,d}\le T_n-nI(x')+o(n)
\end{equation}
uniformly on this entire range. To check the error near zero, note that $x'|\log x'|$ is bounded for $x'\le1$; for $1\le x'\le O(\log\ell)$ it is $O(\log\ell\log\log\ell)$. The remaining terms divided by $\ell$ tend to zero uniformly. The term arising from $1/(2n)$ is $O(\ell)$ before division by $n$. The case $d=0$ has count 1.

For larger $d$, a separate bound follows by encoding the deleted peak positions, values and their order, which determine all surviving values in decreasing order:
\[
 b_{h,d}\le\binom nh^2h!\le4^n n^h.
\]
Consequently for $d>C_0 n\log\ell/\ell$,
\begin{equation}\label{eq:tail}
 \log b_{h,d}-T_n\le-\tfrac12 d\ell+\tfrac n2\log\ell+O(n)
 \le-\tfrac32 n\log\ell+O(n).
\end{equation}
The estimates are uniform. To obtain the stated remainder, first restrict to $x'= (d+1/2)\ell/n\in[1/2,2]$. In this range the binomial term in \eqref{eq:10upper} contributes $O(n\log\ell/\ell)$, and the displayed identity for $h\log(2d+1)$ has the same error after subtraction of $T_n-nI(x')$. On the intermediate range outside $[1/2,2]$, $I(x')$ is bounded below by a fixed positive constant; \eqref{eq:uniform} therefore makes its contribution exponentially smaller than $\exp(T_n)$. The far tail and the zero-deficit atom are also negligible. Summing at most $n+1$ terms yields $\log a_n\le T_n+O(n\log\ell/\ell)$. For the lower bound, take an admissible $d$ nearest $n/\ell$. Then $d\ell/n=1+O(\ell/n)$, $nI(d\ell/n)=O(\ell^2/n)$ and $r=O(\ell)$. The loss in \eqref{eq:10lower} is $O(n\log\ell/\ell+\ell^2)=O(n\log\ell/\ell)$, as is the correction in the displayed expansion for $h\log(2d)$. Thus $\log a_n\ge T_n-O(n\log\ell/\ell)$, proving \eqref{eq:count}.

\emph{The large deviation principle.} For any admissible $d_n$ with $d_n\ell/n\to x>0$, \eqref{eq:local} now gives the point-mass estimate
\[n^{-1}\log\Prob(D_n=d_n)\to-I(x).\]
For closed sets, \eqref{eq:uniform} bounds the probability of their intersection with the intermediate range by $(n+1)\exp[-n\inf I(x')+o(n)]$. The shift $x'-d\ell/n=\ell/(2n)$ tends to zero. To justify the infimum limit, take a sequence of near minimizers: bounded rate confines them to a compact subset of $(0,\infty)$; any limit belongs to the closed set and continuity applies. If no such bounded sequence exists, the infimum tends to infinity. The zero-deficit atom has log probability $-T_n+o(n)$, and \eqref{eq:tail} handles the remaining range. These bounds give the closed-set upper bound of the large deviation principle. For an open set containing some $x>0$, take admissible deficits nearest $xn/\ell$ and apply the point-mass estimate; taking the supremum of these lower bounds gives the open-set lower bound. For an open set with no positive point the lower bound is trivial. The rate is good since it is continuous on $(0,\infty)$ and diverges at both ends.

\emph{Moments and endpoint corrections.} The rate function has its unique minimum, equal to zero, at $x=1$. Thus for every $\varepsilon>0$ the closed-set bound gives $\Prob(|Y_n-1|\ge\varepsilon)\le e^{-c_\varepsilon n}$ for all sufficiently large $n$ and some $c_\varepsilon>0$. Since $0\le Y_n\le\ell$, for each fixed $q>0$,
\[
\E|Y_n-1|^q\le\varepsilon^q+(\ell+1)^q e^{-c_\varepsilon n}
\]
for all sufficiently large $n$. First let $n\to\infty$ and then $\varepsilon\downarrow0$ to obtain the asserted moment convergence.

Finally, for $n\ge2$, ascents are isolated and the permitted turn patterns are $213,231$, so
\[
 N_{213}=H_n-\mathbf1_{\pi_{n,1}<\pi_{n,2}},\qquad
 N_{231}=H_n-\mathbf1_{\pi_{n,n-1}<\pi_{n,n}}.
\]
Because $N_{213}+N_{231}+N_{321}=n-2$, the two identities give
\[
N_{321}=D_n-2+\mathbf1_{\pi_{n,1}<\pi_{n,2}}+\mathbf1_{\pi_{n,n-1}<\pi_{n,n}}.
\]
In particular $|N_{321}-D_n|\le2$, and the deterministic scaled error $2\ell/n$ tends to zero.

To transfer the upper bound, fix $\delta>0$ and enlarge a closed set $F$ to its closed $\delta$-neighborhood; the event for the new variable then implies the corresponding event for $Y_n$ for all sufficiently large $n$. Goodness of the rate function permits $\delta\downarrow0$. For the lower bound, each positive point of an open set has a smaller open neighborhood whose $\delta$-enlargement is still in that set. Applying the lower bound to such a neighborhood and optimizing over the points proves the same large deviation principle. The moment convergence follows from the same exponential tail argument. In particular,
\[
\E D_n=\frac n\ell(1+o(1)),\qquad
\E H_n=\frac n2-\frac{n}{2\ell}+o(n/\ell).
\]
The endpoint indicators have expectations between zero and one, so the count identities give all three expectation formulas in Theorem~\ref{thm:10}.
\end{proof}

\subsection{A scaled logarithmic moment generating function}
The exponential transform associated with the speed-$n$ large deviation principle is
\[
\Lambda_n(t)=\frac1n\log\E e^{ntY_n}
            =\frac1n\log\E e^{tD_n\log n}.
\]
The next theorem gives its limit and the range on which that limit is finite.
\begin{theorem}
For real $t<1/2$,
\[
 \lim_{n\to\infty}\frac1n\log\E\exp(tD_n\log n)=-\frac12\log(1-2t).
\]
For $t\ge1/2$ the limit is $+\infty$.
\end{theorem}
\begin{proof}
For $t<1/2$, repeat the uniform upper bound with a cutoff $C_t n\log\ell/\ell$ rather than $4n\log\ell/\ell$, where $(1/2-t)C_t>1/2$. The proof of \eqref{eq:uniform} holds for any fixed $C_t$. The far-tail bound after adding $td\ell$ and subtracting $\log a_n$ is $-(1/2-t)d\ell+(n/2)\log\ell+O(n)$, hence negligible on speed $n$. The zero-deficit atom is negligible as well. In the intermediate region the exponent divided by $n$ is bounded above by $tx'-I(x')+o(1)$ uniformly; the shift makes only an $o(1)$ error. The matching lower bound follows from \eqref{eq:local} at any fixed positive $x$. Maximizing $tx-I(x)$ gives $x=(1-2t)^{-1}$ and the stated value. For $t\ge1/2$, the decreasing permutation has $D_n=n$ and probability $1/a_n$. Its single contribution yields a lower bound diverging after division of the logarithm by $n$, by \eqref{eq:count}.
\end{proof}
The limiting logarithmic moment generating function describes deviations on the scale $n/\log n$. It does not give the variance asymptotics or a central limit theorem on the finer scale of fluctuations around the mean.

\section{Weighted transfer operators}\label{sec:spectral}
The transfer-operator method of Ehrenborg, Kitaev and Perry \cite{EKP2011} provides a way to enumerate permutations avoiding consecutive patterns. To study the occurrences of individual permitted patterns, we attach a separate weight to each of them. For Classes 12--15, the limiting popularities can then be recovered from derivatives of the dominant eigenvalue.

Fix a forbidden set $B\subseteq S_3$. For each permitted pattern $p\in S_3\setminus B$, choose a complex parameter $\theta_p$, and write $\boldsymbol\theta=(\theta_p)_{p\in S_3\setminus B}$. Let $\chi_{\boldsymbol\theta}(a,b,c)$ be zero when the triple has a repeated entry or a forbidden relative order, and let it be $e^{\theta_p}$ when the relative order is the permitted pattern $p$.

On $H=L^2([0,1]^2)$, with Lebesgue measure, define
\[(T_{\boldsymbol\theta}f)(x,y)=\int_0^1\chi_{\boldsymbol\theta}(t,x,y)f(t,x)\,dt.\]
We use the inner product $\langle f,g\rangle=\int_{[0,1]^2}f\overline g$, which is linear in its first argument, and write $1$ for the constant function. Put $T=T_{\boldsymbol0}$. For a bounded operator $A$ on $H$, let $r(A)$ denote its spectral radius, $A^*$ its adjoint and $\|A\|$ its operator norm (unless a different norm is specified). The symbol $I$ denotes the identity operator on the space under consideration. For the positive operators considered below, the positive eigenvalue equal to $r(A)$ is called the Perron eigenvalue when it exists. A strict spectral gap means that every other spectral value has modulus strictly less than the Perron eigenvalue. Eigenfunctions called positive below are strictly positive almost everywhere. For $n\ge2$, define the normalized weighted count $Z_n(\boldsymbol\theta)$ by
\[
Z_n(\boldsymbol\theta)=\frac1{n!}\sum_{w\in A_n(B)}\exp\!\left(\sum_{p\in S_3\setminus B}\theta_pN_p(w)\right).
\]
To see how this count arises from the operator, take $n$ independent uniform variables on $[0,1]$. Their rank permutation is uniform on $S_n$, and a product of $n-2$ successive triple weights vanishes on forbidden permutations. Integrating this product one variable at a time gives
\[Z_n(\boldsymbol\theta)=\langle T_{\boldsymbol\theta}^{n-2}1,1\rangle.\]
The Cauchy--Schwarz inequality shows that $T_{\boldsymbol\theta}$ is bounded. Its square is the integral operator
\[
(T_{\boldsymbol\theta}^2f)(x,y)=\int_0^1\int_0^1\chi_{\boldsymbol\theta}(u,v,x)\chi_{\boldsymbol\theta}(v,x,y)f(u,v)\,du\,dv.
\]
This kernel is bounded and hence square integrable, so $T_{\boldsymbol\theta}^2$ is Hilbert--Schmidt and compact. The family $T_{\boldsymbol\theta}$ is entire in operator norm because it is a finite sum of fixed bounded operators multiplied by exponentials. It remains to identify the dominant spectral value in the four classes in which we will use this method.
\begin{proposition}\label{prop:spectral}
In each of Classes 12--15, the transfer operator with arbitrary strictly positive weights on the permitted patterns has a positive algebraically simple spectral radius, positive left and right eigenfunctions, and a strict spectral gap.

At unit weights, put $\lambda=r(T)$, choose positive functions $\phi,\psi$ satisfying $T\phi=\lambda\phi$ and $T^*\psi=\lambda\psi$, and define $T_p=\left.\partial_{\theta_p}T_{\boldsymbol\theta}\right|_{\boldsymbol0}$. In a complex neighborhood of $\boldsymbol0$, the simple eigenvalue has an analytic continuation $\lambda(\boldsymbol\theta)$. Every permitted popularity exists, is positive, and satisfies
\[L(B,p)=\left.\partial_{\theta_p}\log\lambda(\boldsymbol\theta)\right|_{\boldsymbol0}=\frac{\langle T_p\phi,\psi\rangle}{\lambda\langle\phi,\psi\rangle}.\]
There are constants $c_p$ and $0<q<1$ such that
\[
e_{n,p}=nL(B,p)+c_p+O(q^n),\qquad
e_{n,p}-e_{n-1,p}=L(B,p)+O(q^n).
\]
\end{proposition}
\begin{proof}
\emph{A positive transition kernel.} Fix strictly positive pattern weights and, in the first part of the proof, write $T$ for the corresponding weighted operator. We show that $T^6$ has a strictly positive kernel by constructing six-step extensions between any two pairs of distinct values in $(0,1)$.

For Class 14, given distinct interior endpoints $(a,b)$ and $(c,d)$, append $t,x,y,z,c,d$. If $a<b$, choose $b<x<t<1$; the first two triples are $123,132$. If $a>b$, choose $0<x<t<b$; the first two triples are $321,321$. In either case choose $0<y<z<\min(x,c,d)$. The last four triples have orders $321,312,123$, and either $123$ or $132$. Each choice defines an open positive-measure region, so $T^6$ has a strictly positive kernel almost everywhere. The weights of all these extensions are positive.

For Classes 12 and 13, given an initial pair $(a,b)$ and target pair $(c,d)$ of distinct interior values, append $t,x,y,z,c,d$ as follows. If $a<b$, choose $a<t<b$; if $a>b$, choose $0<t<b$. Then choose $0<y<x<\min(t,c,d)$. If $c<d$, choose $c<z<d$; if $c>d$, choose $c<z<1$. The six triples in this extension have relative orders respectively $132$ or $321$, $321$, $321$, $213$, $132$, and $213$ or $321$. All are allowed in both classes. The inequalities define a positive-measure open set of the four bridge variables $(t,x,y,z)$ for every such pair of endpoints. Hence $T^6$ has a strictly positive kernel almost everywhere in both classes.

For Class 15, given an initial pair $(\alpha,\beta)$ and a target pair $(\gamma,\delta)$ of distinct interior values, append $t,x,y,z,\gamma,\delta$. Choose
\[
0<t<\min(\alpha,\beta),\qquad 0<x<y<\min(t,\gamma,\delta).
\]
If $\gamma<\delta$, choose $y<z<\gamma$; otherwise choose $\delta<z<\gamma$. The six triples are, in order,
\[
231\text{ or }321,\quad321,\quad312,\quad123,\quad123,\quad123\text{ or }231.
\]
All six triples are allowed. Again the strict inequalities define a positive-measure set of bridge variables. Thus for each of Classes 12--15 and all strictly positive pattern weights, the sixth power has a bounded kernel which is strictly positive almost everywhere.

\emph{The Perron eigenvalue and spectral gap.} Set $K=T^6$. Its strictly positive kernel makes $K$ positivity improving: it sends every nonzero nonnegative function to a function that is strictly positive almost everywhere. The transposed kernel gives the same property for $K^*$. In particular, both operators are irreducible on $L^2$: no subspace of functions supported on a measurable set of positive measure with positive-measure complement is invariant. Since $K$ and $K^*$ are compact, the positive-operator theorem on $L^p$ of \cite[Theorem~6.2(ii)--(iii)]{DLZ2025}, which combines de Pagter's theorem with Perron--Jentzsch theory, applies with $p=2$. It yields $\kappa=r(K)>0$, an algebraically simple eigenvalue with positive right and left eigenfunctions $\phi,\psi$.

To exclude other eigenvalues of modulus $\kappa$, suppose $Kf=\nu f$, $f\ne0$, and $|\nu|=\kappa$. Then $K|f|\ge\kappa|f|$. Pairing with $\psi>0$ forces equality almost everywhere. The equality case in the integral triangle inequality, with an almost everywhere strictly positive kernel, implies that $f$ has a constant complex phase on its nonzero set. Consequently $f$ is a constant multiple of $|f|$ and $\nu=\kappa$. Thus there is no other peripheral eigenvalue.

The simplicity assertion can also be seen at the level of generalized eigenvectors: a nontrivial Jordan chain would give $(K-\kappa I)g=\phi$ for some $g$. Pairing with $\psi$ would imply $0=\langle\phi,\psi\rangle>0$.

Since $T^2$ is compact, $T$ is power compact. Thus every nonzero spectral value is an isolated eigenvalue of finite algebraic multiplicity. Since $T$ commutes with $K$, $T\phi$ belongs to the one-dimensional eigenspace of $K$, and is a positive multiple of $\phi$. Its multiplier is $\lambda=\kappa^{1/6}>0$; the adjoint argument gives $T^*\psi=\lambda\psi$. If $|\nu|=\lambda$ for another eigenvalue of $T$, spectral mapping gives $\nu^6=\kappa$, and its eigenvector must be a multiple of $\phi$, forcing $\nu=\lambda$. A generalized eigenvector of $T$ at $\lambda$ is a generalized eigenvector of $K$ at $\kappa$ (factor $T^6-\kappa I$ by $T-\lambda I$); the latter generalized eigenspace is one-dimensional. Hence $\lambda$ is algebraically simple and strictly dominates all other spectral values in modulus.

\emph{Analytic perturbation and mean counts.} Return now to unit weights. Norm-analytic perturbation of an isolated simple eigenvalue (see \cite[Ch.~VII]{Kato1995}) provides an analytic spectral projection $P(\boldsymbol\theta)$ and eigenvalue $\lambda(\boldsymbol\theta)$; these follow from the resolvent contour formula. Set $c(\boldsymbol\theta)=\langle P(\boldsymbol\theta)1,1\rangle$. At zero the positive left and right eigenfunctions give $c(\boldsymbol0)>0$. Choose a circle $|\zeta|=r$ with the remaining spectrum in its interior and $r<\lambda$. On a sufficiently small complex polydisc, the resolvent of the restriction to the complementary spectral subspace is uniformly bounded on this circle, $c(\boldsymbol\theta)\ne0$, and $|\lambda(\boldsymbol\theta)|>r$. The contour representation for powers then gives, uniformly on the polydisc,
\[Z_n(\boldsymbol\theta)=c(\boldsymbol\theta)\lambda(\boldsymbol\theta)^{n-2}(1+O(q_0^n)),\qquad 0<q_0<1.\]
Using Cauchy's derivative estimate on a smaller polydisc controls the derivative of the relative error by $O(q_0^n)$. Taking a local logarithm and differentiating at zero gives the expectation expansion, with $c_p=\left.\partial_{\theta_p}\log c(\boldsymbol\theta)\right|_{\boldsymbol0}-2L_p$. Differentiating the eigenvalue equation against $\psi$ gives the derivative representation. Finally $\langle T_p\phi,\psi\rangle$ is the integral of $\phi(t,x)\psi(x,y)$ over the positive-volume open region of triples of order $p$; it is strictly positive.
\end{proof}
The zero-radius case is treated in Theorem~\ref{thm:10}. Some relations among the limits follow without further spectral calculations. In any permutation, ascent--descent and descent--ascent turns alternate, so their counts differ by at most one. For Class 13 this gives $L_{132}=L_{213}+L_{312}$. For Class 14 complementation gives $L_{123}=L_{321}$ and $L_{132}=L_{312}$. For Class 15 reversal followed by complementation gives $L_{231}=L_{312}$. In Classes 14 and 15, the corresponding equalities between the total counts $M_{n,p}(B)$ hold at every length. In Class 13, the identity between pattern counts has an error of at most one in each permutation.

\paragraph{Single forbidden triples.} Up to reversal and complementation, the singleton forbidden sets are $\{123\}$ and $\{132\}$. With positive weights, their operators dominate positive scalar multiples of the Class 13 and Class 15 operators, respectively. Their sixth powers therefore have strictly positive kernels as well. The same proof gives the Perron conclusions, the mean expansions and analytic perturbation in these two cases. This observation permits the joint limit theorem below without any additional spectral hypothesis.

\paragraph{The spectral radius in Class 10.} For the ordinary transfer operator $T$ of this class, $T^{n-2}$ is an integral operator with kernel between zero and one for $n\ge4$. The integral of the kernel is $a_n/n!$, so $\|T^{n-2}\|_{\mathrm{op}}\le\|T^{n-2}\|_{\mathrm{HS}}\le(a_n/n!)^{1/2}$, where the two norms are the operator and Hilbert--Schmidt norms, respectively. The enumeration asymptotic in Theorem~\ref{thm:10} and Stirling's formula imply $(a_n/n!)^{1/n}\to0$. The spectral radius formula therefore gives $r(T)=0$. This explains why the Perron-eigenvalue approach of Section~\ref{sec:spectral} cannot be used in this class.

\section{Joint Gaussian limits and exponential concentration}\label{sec:clt}
So far we have used the weighted operator to determine mean popularities. The uniform spectral expansion in Proposition~\ref{prop:spectral} gives more information: the second derivatives of the logarithmic moment generating function yield the covariances, while its higher derivatives give the remaining cumulants. We use this expansion to obtain a joint Gaussian limit for the pattern counts.

Fix one of Classes 12--15 or either singleton-avoidance type covered at the end of Section~\ref{sec:spectral}. Let $\mathcal P=S_3\setminus B$ and let
$\boldsymbol N_n=(N_p)_{p\in\mathcal P}$ be the vector of permitted counts in a uniformly chosen avoiding permutation $W_n$; here $N_p$ abbreviates $N_p(W_n)$. Put
\[
\gamma(\boldsymbol\theta)=\log\!\frac{\lambda(\boldsymbol\theta)}{\lambda(\boldsymbol0)},
\qquad \boldsymbol L=\nabla\gamma(\boldsymbol0),
\qquad \Sigma=\nabla^2\gamma(\boldsymbol0).
\]
We call $\gamma$ the joint pressure; for real $\boldsymbol\theta$ near zero it equals $\lim_{n\to\infty}n^{-1}\log\E e^{\boldsymbol\theta\cdot\boldsymbol N_n}$ by Proposition~\ref{prop:spectral}. The logarithm is the analytic branch satisfying $\gamma(\boldsymbol0)=0$. Joint cumulants are the partial derivatives at zero of the logarithm of this moment generating function. We use $\operatorname{Cov}$ and $\operatorname{Var}$ for covariance and variance, and $\mathcal N(0,\Sigma)$ for the centered Gaussian law with covariance matrix $\Sigma$, which may be singular.

\begin{theorem}\label{thm:clt}
For each of Classes 12--15, and for either singleton-avoidance type in Section~\ref{sec:singletons},
\[
\operatorname{Cov}(\boldsymbol N_n)=n\Sigma+C+O(q^n),
\qquad
\frac{\boldsymbol N_n-n\boldsymbol L}{\sqrt n}
\ \xrightarrow{\ d\ }\ \mathcal N(0,\Sigma)
\]
for some constant matrix $C$ and $0<q<1$. Every fixed joint cumulant has the corresponding expansion $n$ times the derivative of $\gamma$ at zero, plus a constant and $O(q^n)$. Moreover, for every $\varepsilon>0$ there are $c_\varepsilon>0$ and $K_\varepsilon<\infty$ such that
\[
\Prob\!\left\{\max_{p\in\mathcal P}|N_p/n-L_p|\ge\varepsilon\right\}
\le K_\varepsilon e^{-c_\varepsilon n}.
\]
\end{theorem}
\begin{proof}
The uniform analytic expansion proved in Proposition~\ref{prop:spectral}, including the singleton extension in Section~\ref{sec:spectral}, gives
\[
\log\E e^{\boldsymbol\theta\cdot\boldsymbol N_n}
=(n-2)\gamma(\boldsymbol\theta)+\beta(\boldsymbol\theta)+O(q^n),
\qquad
\beta(\boldsymbol\theta)=\log c(\boldsymbol\theta)-\log c(\boldsymbol0).
\]
The error is uniform and analytic on a fixed complex neighborhood. Cauchy's estimate therefore permits any fixed number of derivatives, proving the cumulant and covariance expansions. Since covariance matrices divided by $n$ are positive semidefinite, so is their limit $\Sigma$.

For any fixed real vector $\boldsymbol t$, substitute $\boldsymbol\theta=i\boldsymbol t/\sqrt n$. Taylor's formula gives, after subtracting the centering term,
\[
\log\E\exp\!\left(i\boldsymbol t\cdot
\frac{\boldsymbol N_n-n\boldsymbol L}{\sqrt n}\right)
=-\tfrac12\boldsymbol t^{\mathsf T}\Sigma\boldsymbol t+O(n^{-1/2}).
\]
The multivariate continuity theorem for characteristic functions proves the stated convergence, including singular $\Sigma$. This is the quasi-powers argument (see \cite{Hwang1998,HeubergerKropf2018}); the characteristic-function calculation does not require $\Sigma$ to be invertible.

Let $e_p$ denote the unit vector in the coordinate indexed by $p$. For one coordinate, analyticity gives $\gamma(se_p)-sL_p=O(s^2)$ uniformly for sufficiently small real $s$. Exponential Markov's inequality bounds the upper deviation probability by a constant times $\exp(n[O(s^2)-s\varepsilon])$. Choose a sufficiently small positive $s$ to make the exponent negative; use a negative $s$ for the lower deviation. A union bound over the finitely many permitted patterns completes the proof.
\end{proof}

Two relations force the covariance matrix to be singular. First, $\sum_{p\in\mathcal P}N_p=n-2$. Second, for a permutation $w=w_1\cdots w_n$, let $\varepsilon_i=\mathbf1_{w_i<w_{i+1}}$ for $1\le i<n$. The contribution of window $i$ to the number of ascent--descent turns minus descent--ascent turns is $\varepsilon_i-\varepsilon_{i+1}$. Summing gives $\varepsilon_1-\varepsilon_{n-1}$. Thus, in the indicated pattern orders, the following vectors belong to the kernel of $\Sigma$, in addition to the all-ones vector:
\[
\begin{array}{c|c|c}
\text{class}&\text{pattern order}&\text{boundary-balance vector}\\\hline
12&(132,213,321)&(1,-1,0)\\
13&(132,213,312,321)&(1,-1,-1,0)\\
14&(123,132,312,321)&(0,1,-1,0)\\
15&(123,231,312,321)&(0,1,-1,0).
\end{array}
\]
Indeed the corresponding linear combination of counts is bounded by one, so its variance divided by $n$ tends to zero. Positive semidefiniteness then makes the vector a null vector of $\Sigma$. Section~\ref{sec:covariance-rank} shows that these are all the null directions and treats the singleton classes as well.

\section{The dimension and lattice of the fluctuations}\label{sec:covariance-rank}

A joint central limit theorem leaves two questions unanswered. Which linear combinations have variance of order $n$? For those that do, can the Gaussian density predict the probability of an individual integer value? The second question involves integer differences of counts. It is possible for two counts to have proportional Gaussian fluctuations while their point probabilities behave differently. We will see this in Class 12.

\subsection{The graph and the integer differences}

Fix a window length $m\ge2$, let $d=m-1$, and write $E\subseteq S_m$ for the permitted orders. Form a directed multigraph on $V=S_d$. The edge $p\in E$ runs from $u_p=\operatorname{st}(p_1,\ldots,p_d)$ to $v_p=\operatorname{st}(p_2,\ldots,p_m)$. We retain loops and parallel edges. Successive windows trace a walk in this graph. Write $\partial$ for its incidence matrix, with column $\boldsymbol e_{v_p}-\boldsymbol e_{u_p}$ for edge $p$. For a word of length $n\ge d$, let $U,V'$ be the orders of the first and last $d$ entries. The count vector $\boldsymbol N$ satisfies
\begin{equation}\label{eq:boundary}
 \mathbf1^{\mathsf T}\boldsymbol N=n-d,\qquad
 \partial\boldsymbol N=\boldsymbol e_{V'}-\boldsymbol e_U .
\end{equation}
Consequently two words of the same length with the same end orders have count difference in the lattice
\[
 \mathcal L=\{z\in\mathbb Z^E:\partial z=0,\ \mathbf1^{\mathsf T}z=0\}.
\]
To use such a difference inside a longer permutation we must keep the actual values at the ends fixed. Equal orders alone would not control the windows crossing the replacement.

\paragraph{Bridge condition.}
For some fixed $k\ge d$, each of the $(2d)!$ joint orders of the first and last $d$ entries occurs in an allowed word of length $k+d$. This is the primitivity condition in \cite[Sec.~4]{EP}. Equivalently, any two $d$-tuples of jointly distinct values in $(0,1)$ can be joined by $k$ steps, with an open set of choices for the $k-d$ intermediate entries. Indeed, assign each intermediate rank to its required gap between the given endpoint values. When $k=d$ the intermediate tuple is empty and has volume one. In particular the graph is strongly connected. The converse fails even with aperiodicity. Class 10 has two communicating vertices and a loop, but its operator has spectral radius zero.

The following strengthening of walk realization is the main combinatorial step. The overlap graph, its cycle polytope and realization of individual walks are studied by Borga and Penagui\~ao \cite{BP}. Here both realizations must admit the same exterior.
\begin{lemma}\label{lem:replacement}
Under the bridge condition, every nonzero $z\in\mathcal L$ occurs as the count difference of two blocks of the same length $h>2d$ with the same first and last $d$ real entries. More precisely, there are open product boxes $U_0,U_1$ for the two ends and disjoint open boxes $B_0,B_1$ for the $h-2d$ interior entries, all of positive volume. For $i=0,1$, the orders of all windows are fixed and allowed throughout $U_0\times B_i\times U_1$, with count vectors differing by $z$.
\end{lemma}
\begin{proof}
Choose a strictly positive integer circulation $b$ by summing one directed cycle through each edge. For an integer $M$ sufficiently large, $Mb$ and $Mb+z$ are strictly positive circulations of the same total size $L\ge d$. The corresponding directed multigraphs have Euler tours starting at the same chosen vertex. These tours have the same length, initial order and terminal order.

Realize each tour as a word of length $L+d$ in $(1/3,2/3)$. Start with the prescribed order and, at each step, insert a fresh real value in the open interval specified by its rank among the preceding $d$ entries and itself. All previous windows are undisturbed. Returning to a vertex prescribes an order, not equality of values.

Fix a left $d$-tuple below $1/3$ and a right $d$-tuple above $2/3$, each with distinct entries. The joint order of the left tuple and the initial tuple of either tour is the same. Use one bridge order for these two joins. Use one more bridge order for the two right joins. The bridge entries may differ in the two realizations. Their lists of window orders agree, so the added $2k$ windows do not change the difference $z$. The resulting length is $h=d+L+2k$. All comparisons are strict. Shrinking the coordinate intervals around each realization and intersecting the two neighborhoods of the common ends gives the required boxes. Different counts force disjoint interiors.
\end{proof}

\subsection{Rank and a lattice local limit}

Give an allowed word of ranks probability proportional to $\exp(\theta\cdot\boldsymbol N)$, for a fixed $\theta\in\mathbb R^E$. We write $\Prob_\theta$ and $\E_\theta$ for this law. At $\theta=0$ it is uniform. Let $w_\theta(x_0,\ldots,x_d)$ be the weight $e^{\theta_p}$ for order $p\in E$, and zero for a forbidden order or a tie. Extend the operator of Section~\ref{sec:spectral} to $L^2([0,1]^d)$ by
\[
 (T_\theta f)(x_1,\ldots,x_d)=\int_0^1 w_\theta(t,x_1,\ldots,x_d)
 f(t,x_1,\ldots,x_{d-1})\,dt .
\]
Put $P(\theta)=\log r(T_\theta)$, $\mu=\nabla P(\theta)$, $\Sigma_\theta=\nabla^2P(\theta)$, and $r=|E|-|V|$. For a positive definite $r\times r$ matrix $A$ write
\[
 g_A(x)=(2\pi)^{-r/2}(\det A)^{-1/2}\exp(-x^{\mathsf T}A^{-1}x/2).
\]

\begin{theorem}\label{thm:lattice}
Assume the bridge condition. For every fixed real $\theta$, $P$ is real analytic near $\theta$ and
\[
 \lim_{n\to\infty}n^{-1}\operatorname{Cov}_\theta(\boldsymbol N)=\Sigma_\theta,\qquad
 \operatorname{rank}\Sigma_\theta=r .
\]
A score $a\in\mathbb R^E$ is in the kernel exactly when, for a constant $c$ and a function $f:V\to\mathbb R$,
\begin{equation}\label{eq:potential}
 a_p=c+f(v_p)-f(u_p)\qquad(p\in E).
\end{equation}
If $r>0$, let $Q$ be any integer $r\times |E|$ matrix with $Q\mathcal L=\mathbb Z^r$. Then $A=Q\Sigma_\theta Q^{\mathsf T}$ is positive definite. Uniformly in $y\in\mathbb Z^r$,
\begin{equation}\label{eq:localCLT}
 n^{r/2}\Prob_\theta\{Q\boldsymbol N=y\}
 =g_A\left(\frac{y-nQ\mu}{\sqrt n}\right)+O(n^{-1/2}).
\end{equation}
If we also prescribe $U=u,V'=v$ in the event on the left, multiply the density on the right by $\pi_{uv}=\lim_n\Prob_\theta\{U=u,V'=v\}$. This limit exists and factors as the product of the two limiting endpoint probabilities.
\end{theorem}

Such a $Q$ always exists. In fact, $\mathcal L$ is the integer kernel of the matrix with rows $\partial$ and $\mathbf1^{\mathsf T}$. The quotient $\mathbb Z^E/\mathcal L$ is isomorphic to the image of that matrix, a free abelian group. A basis of $\mathcal L$ therefore extends to an integer basis of $\mathbb Z^E$. Taking the coordinates along the basis of $\mathcal L$ in this extension gives $Q$. For triples we give coordinate projections directly below.

\begin{proof}
\emph{Spectral expansion.} The operator is bounded by Cauchy--Schwarz. Its $d$th power has a bounded kernel, namely a product of $d$ weights, and its $k$th power has a bounded kernel strictly positive almost everywhere by the bridge condition. The positive-power argument of Proposition~\ref{prop:spectral}, with $k$ in place of six, gives a simple positive leading eigenvalue $\lambda$ and a strict gap. The argument uses the same compactness, positivity and dual positivity for every real $\theta$. For complex $s$ near zero the transfer operator $T_{\theta+s}$ depends analytically on $s$. The contour argument there gives
\begin{equation}\label{eq:power}
 T_{\theta+s}^{j}=\lambda(\theta+s)^j\bigl(\Pi(s)+O(q^j)\bigr),\qquad
 \Pi(0)g=\phi\,\frac{\langle g,\psi\rangle}{\langle\phi,\psi\rangle},
\end{equation}
in operator norm, uniformly for some $q<1$. Here $\phi,\psi$ are the positive right and left eigenfunctions at $\theta$. Use the analytic branch of $\log\lambda(\theta+s)$ through $P(\theta)$. The normalizing integral $Z_n(\theta)=\langle T_\theta^{n-d}1,1\rangle$ is the sum of weights divided by $n!$. The logarithm of $Z_n(\theta+s)/Z_n(\theta)$ therefore gives the covariance limit upon differentiation, just as in Theorem~\ref{thm:clt}.

\emph{The null directions.} Since the graph is strongly connected, $\partial$ has rank $|V|-1$. The total row is independent of its rows, as is seen by pairing with the positive circulation $b$. Thus $\mathcal L$ spans a real space of dimension $r$ (the defining equations are integral). Its orthogonal complement consists of \eqref{eq:potential}. Such a score sums to $c(n-d)+f(V')-f(U)$, with bounded variance.

For the converse fix $z\in\mathcal L$ with $a\cdot z\ne0$, and take the boxes of Lemma~\ref{lem:replacement}. Work with independent uniform coordinates, reweighted by the product of their window weights. A block starting at position $j+1$ has $\ell=n-h-j$ coordinates following it. Write $F_j$ for its two ends lying in $U_0,U_1$ and $M_i$ for multiplication by $\mathbf1_{U_i}$. With $S=M_1T_\theta^{h-d}M_0$,
\[
 \Prob_\theta(F_j)=\frac{\langle T_\theta^\ell S T_\theta^j1,1\rangle}{Z_n(\theta)}
 =\frac{\langle S\phi,\psi\rangle}{\lambda^{h-d}\langle\phi,\psi\rangle}
 +O(q^j+q^\ell).
\]
The leading term is positive by integration over either full box. It follows that $\Prob_\theta(F_j)\ge\eta>0$ uniformly for blocks in the middle half of the word and all sufficiently large $n$.

Pack disjoint blocks of length $h$ into this half, and condition on all coordinates outside their interiors. Call the resulting information $\mathcal F$. A window touching an interior lies in that block because the $d$ entries at either end are fixed. Hence the density factors over the interiors, and the total score is a fixed term plus a sum of conditionally independent scores. On $F_j$ each alternative has conditional probability at least
\[
 p_i=|B_i|\left(\frac{\min_{p\in E}e^{\theta_p}}
 {\max_{p\in E}e^{\theta_p}}\right)^{h-d}>0 .
\]
Indeed, the denominator is at most the maximum product of the $h-d$ weights, as the full interior cube has volume one. The two-copy identity for variance gives conditional variance at least $p_0p_1(a\cdot z)^2$ for this block on $F_j$. Taking expectations and using total variance yields
\[
 a^{\mathsf T}\Sigma_\theta a\ \ge\ \frac{\eta p_0p_1}{2h}(a\cdot z)^2>0.
\]
This proves the kernel and rank claims. For $t\ne0$ in $\mathbb R^r$, surjectivity of $Q$ on $\mathcal L$ supplies a $z$ with $t\cdot Qz\ne0$, proving positive definiteness of $A$.

\emph{Excluding extra periods.} For $t\in[-\pi,\pi]^r$ put $D_t=T_{\theta+iQ^{\mathsf T}t}$. We show that $r(D_t)<\lambda$ for $t\ne0$. Domination $|D_t g|\le T_\theta|g|$ gives the weak inequality by iteration. If equality held, power compactness would supply an eigenfunction $g\ne0$ with eigenvalue of modulus $\lambda$. Then $T_\theta|g|\ge\lambda|g|$, with equality almost everywhere by pairing with $\psi$. Thus $|g|$ is a positive multiple of $\phi$.

Choose $z\in\mathcal L$ with $e^{it\cdot Qz}\ne1$, possible since $Q\mathcal L=\mathbb Z^r$. For the two alternatives of Lemma~\ref{lem:replacement}, the phases of the products of weights differ by this factor. At every pair of endpoints in $U_0\times U_1$ the kernel integral for $D_t^{h-d}$ therefore has strictly smaller modulus than the kernel of $T_\theta^{h-d}$. Indeed, both interior boxes have positive volume and strict triangle inequality holds for their two contributions. As $|g|>0$ almost everywhere, integration in the initial endpoint gives
\[
 |D_t^{h-d}g|<T_\theta^{h-d}|g|
 \quad\text{almost everywhere on }U_1,
\]
contrary to the eigenfunction identities. On each compact subset of the frequency cube avoiding zero the strict gap is uniform. To see this, use the spectral radius formula to choose at each point a power with norm less than the corresponding power of $\lambda$. This persists on a neighborhood with a fixed strict ratio. A finite cover and division into multiples of each chosen power and a bounded remainder give $\|D_t^j\|\le C\lambda^j q_1^j$ for some $q_1<1$.

\emph{Fourier inversion.} We give the details to specify the lattice and the endpoint factor. The argument is the spectral characteristic-function method, as in \cite[Sec.~5]{HP}. For the two prescribed endpoints let $f_u,f_v$ be their order-chamber indicators on $[0,1]^d$. Use $f_u=f_v=1$ for the unrestricted statement. The Fourier transform of the corresponding possibly unnormalized law is
\[
 \frac{\langle D_t^{n-d}f_u,f_v\rangle}{Z_n(\theta)} .
\]
At zero its limit is
\[
 \pi_{uv}=\frac{\langle f_u,\psi\rangle}{\langle1,\psi\rangle}
           \frac{\langle\phi,f_v\rangle}{\langle\phi,1\rangle}.
\]
Near zero, after centering at $nQ\mu$, \eqref{eq:power} gives the transform in the form
\[
 e^{nF(t)}\bigl(b(t)+O(q_2^n)\bigr),\qquad
 F(t)=P(\theta+iQ^{\mathsf T}t)-P(\theta)-it\cdot Q\mu
     =-\tfrac12t^{\mathsf T}At+O(|t|^3).
\]
Here $q_2<1$ and the analytic factor $b(t)=\pi_{uv}+O(|t|)$ absorbs the fixed shift from $n-d$ to $n$. Choose $\delta>0$ with $\Re F(t)\le-c|t|^2$ for $|t|\le\delta$. Set $t=s/\sqrt n$. For $|s|\le\delta\sqrt n$, subtracting $\pi_{uv}\exp(-s^{\mathsf T}As/2)$ leaves an error bounded by
\[
 C e^{-c'|s|^2}\left(q_2^n+\frac{|s|+|s|^3}{\sqrt n}\right).
\]
For the exponential difference integrate the derivative along the segment between the two exponents, whose real parts are both at most $-c'|s|^2$. The displayed bound has integral $O(n^{-1/2})$. The rest of the scaled cube contributes $O(n^{r/2}q_1^{n-d})$, and the omitted Gaussian tail is exponentially small. Fourier inversion with factor $(2\pi)^{-r}$ now gives \eqref{eq:localCLT} and its endpoint version. Uniformity follows since the oscillating factor involving $y$ has modulus one.
\end{proof}

\subsection{Triples and a direct check of rank three}

\begin{theorem}\label{thm:covariance-rank}
For every choice of positive weights, the limiting covariance of the permitted counts has rank one in Class 12, two in Classes 13--15, and three when exactly one triple is forbidden. Its kernel is spanned by the total and the turn balance. In the uniform law, and also at any such fixed weights, \eqref{eq:localCLT} holds for the following choices of counts:
\[
\begin{array}{c|l@{\qquad}c|l}
\text{Class}&\text{counts}&\text{Class or forbidden set}&\text{counts}\\\hline
12&132&15&123,231\\
13&132,213&\{123\}&132,213,231\\
14&123,132&\{132\}&123,213,231
\end{array}
\]
The other singletons follow by reversal and complementation. The joint limiting covariance of $(N_{312},N_{321})$ in Class 13 and of $(N_{123},N_{321})$ in each of Classes 14 and 15 is positive definite.
\end{theorem}
\begin{proof}
The sixth-power bridges in Proposition~\ref{prop:spectral} work for all these classes, including singletons by domination and symmetry. For $d=2$ the two vertices are the increasing and decreasing pairs. In addition to the total row the only independent row is, up to sign, the turn vector $b_p=\mathbf1_{p_1<p_2}-\mathbf1_{p_2<p_3}$. Hence the rank is $|E|-2$ by Theorem~\ref{thm:lattice}. The pressure is strictly convex on every affine subspace parallel to the orthogonal complement of these two rows.

Given integer values of a difference on the listed coordinates, determine the two omitted coordinates by the total and turn equations with zero right sides. For omitted patterns $p,q$ the absolute determinant is $|b_p-b_q|$. In every row displayed above this equals one, so the solution is integral. For the three pairs in the positive-definiteness assertion the determinant has absolute value two. The real solution still exists uniquely, which proves positive definiteness, but the same argument would not give the unit-lattice conclusion.
\end{proof}

For a direct check of the singleton assertion we give short replacements that bypass the Euler-tour construction. Each row lists the same five coordinates within its group.
\begin{center}\small
\begin{tabular}{clc}\toprule
Forbidden&Word&Counts in order $(132,213,231,312,321)$\\\midrule
$123$&$1635427$&$(2,1,0,1,1)$\\
&$1643527$&$(1,2,1,0,1)$\\
&$1645327$&$(1,1,1,1,1)$\\
&$1654327$&$(1,1,0,0,3)$\\\midrule
&&Counts in order $(123,213,231,312,321)$\\\midrule
$132$&$4512367$&$(3,0,1,1,0)$\\
&$4521367$&$(2,1,1,0,1)$\\
&$4523167$&$(1,1,2,1,0)$\\
&$4531267$&$(2,0,1,1,1)$\\\bottomrule
\end{tabular}
\end{center}
For example, $4521367$ has windows $231,321,213,123,123$. Subtracting the first vector in each group from the other three and retaining the first three coordinates gives
\[
 D_{123}=\begin{pmatrix}-1&1&1\\-1&0&1\\-1&0&0\end{pmatrix},\qquad
 D_{132}=\begin{pmatrix}-1&1&0\\-2&1&1\\-1&0&0\end{pmatrix}.
\]
Both determinants are $-1$. The first and last two entries agree within a group. Assign rank $j$ the interval $((j-1/4)/8,(j+1/4)/8)$. For every choice of the four end values in their intervals, the four possible interiors are disjoint boxes of volume $16^{-3}$. Thus any nonzero linear combination of the three displayed coordinates changes on some pair of boxes. The conditional variance argument above gives a positive variance coefficient. The determinant also shows directly that the three differences generate $\mathbb Z^3$, excluding every nontrivial Fourier period. Seven is the shortest possible length for four such words with four prescribed endpoint ranks, since at length $h\ge4$ there are at most $(h-4)!$ arrangements of the interior.

For comparison, the corresponding two-dimensional variance tests can be checked on the following words. Each row fixes the first and last pairs. The two differences are obtained by subtracting the count vector of the first word from those of the second and third, in the pattern orders at the end of Section~\ref{sec:clt}.
\begin{center}\small
\begin{tabular}{cll}\toprule
Class & Words & Differences\\\midrule
13 & $14263758,14273658,14327658$ & $(0,-1,1,0),(-1,-1,0,2)$\\
14 & $12345678,12364578,12653478$ & $(-2,1,1,0),(-3,1,1,1)$\\
15 & $6724531,6745231,6754231$ & $(-1,1,1,-1),(-1,0,0,1)$\\\bottomrule
\end{tabular}
\end{center}
In Class 15 the first two vectors are $(1,2,1,1)$ and $(0,3,2,0)$. Each pair of differences is linearly independent. This suffices for variance, whereas the local estimate uses the full lattice identified above.

\section{Class 12: explicit means, pressure and covariance}\label{sec:12}
\subsection{Circular spacings and mean popularities}\label{sec:12means}
In Class 12 the restrictions on three consecutive entries take a particularly simple form when the entries are regarded as points on a circle. The allowed triples can be characterized by a condition on two successive circular spacings. We use this representation to recover the known mean popularities and, in Subsection~\ref{sec:12pressure}, to compute the joint fluctuations.

Throughout this section $B=\{123,231,312\}$. Let $E_j$ be the Euler zigzag numbers, defined by
\[
\sec z+\tan z=\sum_{j\ge0}E_j\frac{z^j}{j!}.
\]
The enumeration formula is $a_n=nE_{n-1}$ for $n\ge1$ \cite{KM2005b,EKP2011}. Yonezu \cite{Yonezu2026} gives the exact identity $M_{n,321}=E_{n+1}-2E_n$ for $n\ge3$ and obtains the other first moments by symmetry.
\begin{theorem}[Class 12, mean popularities; Yonezu \cite{Yonezu2026}]\label{thm:12}
For $B=\{123,231,312\}$,
\[L(B,132)=L(B,213)=\tfrac12-\frac{2}{\pi^2},\qquad L(B,321)=\frac4{\pi^2}.\]
In fact $e_{n,p}(B)/n=L(B,p)+O(n^{-1})$ for each permitted $p$.
\end{theorem}
\begin{proof}
Take independent uniform random variables $X_1,\ldots,X_n$ on $[0,1)$ and rank them. Their ranks give a uniform permutation. Write $\{x\}$ for the fractional part of $x$, and put $U_i=\{X_i-X_{i+1}\}$ for $1\le i\le k=n-1$. The map from $(X_1,\ldots,X_n)$ to $(X_1,U_1,\ldots,U_k)$ preserves product Lebesgue measure on the torus: one can generate the original variables by choosing the new coordinates independently and uniformly and using $X_{i+1}=\{X_i-U_i\}$. Conditionally on all the spacings, each $X_i$ remains uniform.

For a triple $(a,b,c)=(X_i,X_{i+1},X_{i+2})$, set $u=\{a-b\}$ and $v=\{b-c\}$. Apart from null sets, the triple is permitted exactly when $u+v<1$. Indeed $a=\{b+u\}$ and $c=\{b-v\}$. If $u+v<1$, the intervals $b\in(0,v)$, $(v,1-u)$, and $(1-u,1)$ yield respectively $213$, $321$, and $132$; these exhaust the permitted patterns. If $u+v>1$ the three intervals separated by $1-u$ and $v$ instead yield the three forbidden patterns (as can also be seen by reversing the circular orientation). Thus conditional on the spacings of a permitted triple, its pattern probabilities are $v$, $1-u-v$, and $u$, respectively.

The conditional joint density of $(U_1,\ldots,U_k)$ given avoidance is proportional to
\[\prod_{i=1}^{k-1}\mathbf1_{u_i+u_{i+1}<1}.\]
Let $K$ act on $L^2[0,1]$ by $(Kf)(u)=\int_0^{1-u}f(v)\,dv$. Its symmetric square-integrable kernel makes it compact and self-adjoint. The normalizing integral is $Z_k=\langle 1,K^{k-1}1\rangle$. The unnormalized marginal density of $U_j$ is $(K^{j-1}1)(u)(K^{k-j}1)(u)$.

The nonzero spectrum of $K$ is obtained from $\lambda g(u)=\int_0^{1-u}g(v)dv$. Differentiating twice gives $\lambda^2g''=-g$ with $g'(0)=0$ and $g(1)=0$; the first derivative or the original integral equation additionally requires $\sin(1/\lambda)=1$. Hence its eigenvalues are $\lambda_m=(-1)^m2/((2m+1)\pi)$ for $m\ge0$, with eigenfunctions $\cos((2m+1)\pi u/2)$. These are the eigenvalues found for the invariant subspace in \cite[Sec.~7]{EKP2011}. In particular $\lambda_0=2/\pi$ is simple with a spectral gap, and $g(u)=\cos(\pi u/2)$ has squared norm $1/2$. Substitution in the integral equation verifies these eigenpairs. The operator $K$ is injective by the fundamental theorem of calculus, so zero is not an eigenvalue. Compact self-adjoint spectral theory gives, for $s\ge0$,
\[\begin{gathered}\lambda_0^{-s}K^s1=d g+R_s,\qquad d=\frac{\langle1,g\rangle}{\langle g,g\rangle},\\ \|R_s\|_2\le C3^{-s},\end{gathered}\]
for some constant $C$. Consequently, for any bounded measurable function $h$, the expectation of $h(U_j)$ under the conditional density differs from $2\int_0^1 h(u)g(u)^2du$ by $O(3^{-(j-1)}+3^{-(k-j)})$. To justify the quotient, divide numerator and denominator by $\lambda_0^{k-1}$, expand the products, and use Cauchy--Schwarz. The rescaled denominator converges to $d^2\|g\|_2^2>0$ with error $O(3^{-(k-1)})$, so is bounded away from zero for all sufficiently large $k$. The constants are independent of $j$.

Taking $h(u)=u$ gives the bulk mean
\[2\int_0^1u\cos^2(\pi u/2)du=\int_0^1u(1+\cos(\pi u))du=\tfrac12-2/\pi^2.\]
The pattern probabilities conditional on the spacings give
\[e_{n,132}=\sum_{i=1}^{k-1}\E(U_i\mid\mathrm{avoidance}),\quad e_{n,213}=\sum_{i=1}^{k-1}\E(U_{i+1}\mid\mathrm{avoidance}).\]
Summing the geometric error yields an $O(1)$ correction to each expected count; the remaining count is $n-2-e_{n,132}-e_{n,213}$. Division by $n$ proves the theorem.
\end{proof}
All three limits are transcendental, since an algebraic value for any one of them would make $\pi^2$ algebraic. The ratio $1/3$ controls the spacing marginals. The joint fluctuations use the full two-coordinate operator and its spectral gap from Proposition~\ref{prop:spectral}.

\subsection{The joint pressure and covariance}\label{sec:12pressure}
Every ascent in Class 12 is isolated. Let $H_n$ be the number of ascents and put $\varepsilon_i=\mathbf1_{w_i<w_{i+1}}$ for $1\le i<n$. For $n\ge2$ the exact identities
\[
N_{132}=H_n-\varepsilon_{n-1},\qquad
N_{213}=H_n-\varepsilon_1,\qquad
N_{321}=n-2-2H_n+\varepsilon_1+\varepsilon_{n-1}
\]
show that the three counts are determined by $H_n$ up to bounded endpoint terms. Thus a joint marking reduces, at the level of pressure, to marking ascents with parameter $s=\theta_{132}+\theta_{213}-2\theta_{321}$ and multiplying each triple weight by $e^{\theta_{321}}$. We extend the circular-spacings representation of Subsection~\ref{sec:12means} to obtain this pressure explicitly.

Let $\omega(s)$ be the unique analytic branch near $s=0$ determined by
\begin{equation}\label{eq:omega}
s=-2\omega(s)\cot\omega(s),\qquad \omega(0)=\pi/2,
\end{equation}
and define
\[
\Lambda(s)=e^{s/2}\frac{\sin\omega(s)}{\omega(s)},\qquad
p(s)=\log\frac{\Lambda(s)}{2/\pi}.
\]
The implicit function theorem applies because the derivative of $-2\omega\cot\omega$ at $\pi/2$ is $\pi$.

\begin{theorem}\label{thm:12pressure}
For Class 12 the joint pressure is
\[
\gamma(\theta_{132},\theta_{213},\theta_{321})
=\theta_{321}+p(\theta_{132}+\theta_{213}-2\theta_{321}).
\]
Set
\[
\mu=\tfrac12-\frac2{\pi^2},\qquad
\sigma^2=\frac{12}{\pi^4}-\frac1{\pi^2}>0,
\qquad v=(1,1,-2)^{\mathsf T}.
\]
Then $\Sigma=\sigma^2vv^{\mathsf T}$. If $H_n$ is the number of ascents, then
\[
\operatorname{Var}(H_n)=n\sigma^2+O(1),\qquad
\frac{H_n-n\mu}{\sqrt n}\xrightarrow{d}\mathcal N(0,\sigma^2).
\]
In particular
\[
\operatorname{Var}(N_{321})
=\left(\frac{48}{\pi^4}-\frac4{\pi^2}\right)n+O(1),
\qquad
\frac{(N_{132}-n\mu,N_{213}-n\mu,N_{321}-n(1-2\mu))}{\sqrt n}
\xrightarrow{d} Zv,
\]
where $Z$ has law $\mathcal N(0,\sigma^2)$.
\end{theorem}
\begin{proof}
On $L^2[0,1]$ define
\[
(A_sg)(u)=\int_0^{1-u}e^{st}g(t)\,dt.
\]
For real $s$ close to zero put
\[
g_s(u)=e^{-su/2}\frac{\sin(\omega(s)(1-u))}{\sin\omega(s)}.
\]
This is positive for $0\le u<1$. Equation~\eqref{eq:omega} and direct differentiation give
$\Lambda(s)g_s'(u)=-e^{s(1-u)}g_s(1-u)$ and $g_s(1)=0$.
Integrating proves $A_sg_s=\Lambda(s)g_s$. Equivalently, differentiating a nonzero eigen-equation twice yields
$g''+sg'+e^s\Lambda^{-2}g=0$, with $g'(0)=0$ and $g(1)=0$; the explicit verification above also fixes the sign lost on differentiating twice.

To identify the eigenvalue in the full two-variable operator, let $\varepsilon(x,y)=\mathbf1_{x<y}$ and
$\widehat T_s f(x,y)=e^{s\varepsilon(x,y)}Tf(x,y)$. Write $u=\{t-x\}$ and $v=\{x-y\}$. The avoidance condition is $u+v<1$, and $\varepsilon(x,y)+x=y+v$. Therefore
\[
F_s(x,y)=e^{s(y+v)}g_s(v)
\quad\Longrightarrow\quad
\widehat T_sF_s(x,y)=e^{s(y+v)}(A_sg_s)(v)=\Lambda(s)F_s(x,y).
\]
Positive weights preserve the positive sixth-power kernel from Proposition~\ref{prop:spectral}. Pairing this positive eigenfunction with the positive left Perron eigenfunction identifies $\Lambda(s)$ as the Perron eigenvalue. All families are norm analytic, so the identity continues to a complex neighborhood of zero. The ascent moment generating function uses initial vector $e^{s\varepsilon(x,y)}$ and terminal vector 1; their Perron coefficient is nonzero at zero. Consequently its logarithm is $(n-2)p(s)$ plus an analytic bounded term and an exponentially small remainder. The analytic boundary term gives $O(1)$ errors in the fixed-order cumulants of $H_n$.

For the three triple weights, set $\alpha=\theta_{132}-\theta_{321}$ and $s=\theta_{132}+\theta_{213}-2\theta_{321}$. For a permitted triple $(t,x,y)$, write $\varepsilon_{\rm previous}=\varepsilon(t,x)$, $\varepsilon_{\rm next}=\varepsilon(x,y)$ and $w=\exp(\theta_{\operatorname{st}(t,x,y)})$. Then
\[
\log w=\theta_{321}+s\varepsilon_{\rm next}+\alpha(\varepsilon_{\rm previous}-\varepsilon_{\rm next}).
\]
If $M_\alpha$ multiplies a function by $e^{\alpha \varepsilon(x,y)}$, this identity is the exact bounded similarity
$T_{\boldsymbol\theta}=e^{\theta_{321}}M_{-\alpha}\widehat T_sM_\alpha$.
It proves the asserted joint pressure.

Finally $\omega'(0)=1/\pi$ and $\omega''(0)=-4/\pi^3$. Differentiating
$\log\Lambda(s)=s/2+\log\sin\omega(s)-\log\omega(s)$ gives $p'(0)=\mu$ and $p''(0)=\sigma^2$. Positivity follows from $\pi^2<12$. Theorem~\ref{thm:clt} now proves the vector limit and covariance formulas. The endpoint identities at the start of this subsection also give the limiting direction $v$.
\end{proof}
This weighted scalar equation extends the unweighted invariant-subspace computation of \cite[Sec.~7]{EKP2011}. General weights and endpoint weights were already developed in \cite{EJ2012}; the class-specific pressure and covariance evaluations are the additional results here.

\subsection{A parity effect in point probabilities}\label{sec:parity}
The Gaussian limit of $N_{321}$ in Class 12 has variance coefficient $4\sigma^2$. This alone misses a persistent difference between adjacent point probabilities. For a positive scalar $a$, let $g_a$ denote the centered normal density with variance $a$.

\begin{proposition}\label{prop:parity}
In the uniform Class 12 law, uniformly in $j\in\mathbb Z$,
\[
 \sqrt n\,\Prob\{N_{321}=j\}
 =\left(1+(-1)^{j-n}(4/\pi-1)^2\right)
 g_{4\sigma^2}\left(\frac{j-4n/\pi^2}{\sqrt n}\right)+O(n^{-1/2}).
\]
\end{proposition}
\begin{proof}
Put $A=\varepsilon_1$, $B=\varepsilon_{n-1}$. Given the spacings, the probability of an ascent at site $i$ is $U_i$, since $X_{i+1}=\{X_i-U_i\}$ and $X_i$ is conditionally uniform. In the spacing calculation of Theorem~\ref{thm:12}, the first marginal has density proportional to $K^{k-1}1$ and the last has the same law. Hence both ascent probabilities tend to
\[
 p=\frac{\int_0^1u\cos(\pi u/2)\,du}{\int_0^1\cos(\pi u/2)\,du}=1-\frac2\pi .
\]
The endpoint assertion of Theorem~\ref{thm:lattice} shows that $A,B$ are asymptotically independent. The exact identities in Section~\ref{sec:12pressure} give
\[
 N_{321}=n-2-2N_{132}+A-B .
\]
For fixed endpoints $A=a,B=b$, the target $j$ requires $N_{132}=(n-2+a-b-j)/2$. Only integral targets contribute. Apply the endpoint version of \eqref{eq:localCLT} to $N_{132}$ with variance coefficient $\sigma^2$. Since $1-2\mu=4/\pi^2$, the bounded shift in the numerator costs $O(n^{-1/2})$ in the scaled probability by the bounded derivative of the normal density. Writing $x=(j-4n/\pi^2)/\sqrt n$, the density becomes $g_{\sigma^2}(-x/2)=2g_{4\sigma^2}(x)$. For $j\equiv n\pmod2$ the two endpoint indicators agree, with limiting probability $p^2+(1-p)^2$. Otherwise the probability tends to $2p(1-p)$. The two multipliers are therefore $1\pm(1-2p)^2$. The error bound follows from the joint estimate in Theorem~\ref{thm:lattice}.
\end{proof}

\section{Class 13: integral formulas and an explicit variance}\label{sec:13integral}
\subsection{Mean popularities from scalar integrals}\label{sec:13means}
The popularity formula in Proposition~\ref{prop:spectral} involves both a right and a left eigenfunction. For Class 13, where $B=\{123,231\}$, these functions can be computed explicitly: a right eigenfunction depends on only one coordinate on the triangle $x<y$. This observation reduces the weighted eigenvalue equation to an ordinary differential equation, and a second reduction gives the left eigenfunction.

Write $L_p=L(B,p)$ and define
\[
 E(t)=e^{t^2/2-t},\qquad I(t)=\int_0^t E(s)\,ds.
\]
There is a unique positive real number $\rho$ with $I(\rho)=1$, because $I$ is strictly increasing from zero to infinity. On $[0,\rho]$ define $G(t)=(1-I(t))/E(t)$ and $J(t)=-G'(t)=1+(t-1)G(t)$. Put
\[
 Q=\int_0^\rho\int_0^t
 (I(t)-I(s))\bigl(sG(t)+1-G(s)\bigr)\,ds\,dt.
\]
\begin{theorem}[Class 13 integral formulas]\label{thm:13integral}
The four permitted popularities are
\begin{align*}
 L_{321}&=\frac{1-E(\rho)}{\rho E(\rho)}, & L_{132}&=\frac{1-L_{321}}2,\\
 L_{312}&=\frac{Q}{\rho E(\rho)}, & L_{213}&=L_{132}-L_{312}.
\end{align*}
The Perron eigenvalue is $1/\rho$. Thus each frequency is determined by $\rho$ and definite integrals of $E,I,G$ and $J$.
\end{theorem}
\begin{proof}
Give $321$ the positive weight $d$ and the other three permitted triples weight 1. Let $z=1/\lambda(d)$, where $\lambda(d)$ is the positive Perron eigenvalue. The positivity proof in Proposition~\ref{prop:spectral} applies to all $d>0$. Let $\phi$ be a positive right eigenfunction. For $x<y$, the permitted incoming triples are $213$ and $312$, so
\[
 \phi(x,y)=z\int_x^1\phi(u,x)\,du=:g(x).
\]
For $x>y$, only $132$ and $321$ are permitted, giving
\[
 \phi(x,y)=z\int_0^y g(u)\,du+d g(x).
\]
Scale $\phi$ so that $\int_0^1g(u)\,du=1$ and set $A(x)=\int_0^x g(u)\,du$. Substitution into the first equation yields
\[
 A'(x)=g(x)=zd+\bigl(z^2(1-x)-zd\bigr)A(x),
 \qquad A(0)=0,\quad A(1)=1.
\]
The integral equations hold almost everywhere; $g$ admits the continuous representative given by this equation. Set $t=z(1-x)$ and $G_d(t)=A(1-t/z)$. The equation becomes
\[
 G_d'(t)=-d-(t-d)G_d(t),\qquad G_d(0)=1,\quad G_d(z)=0.
\]
With $E_d(t)=\exp(t^2/2-dt)$, its solution is
\[
 E_d(t)G_d(t)=1-d\int_0^t E_d(s)\,ds.
\]
Consequently $d\int_0^z E_d(s)\,ds=1$. At $d=1$ the unique positive root is precisely $\rho$. Since $z$ was obtained from the positive Perron eigenfunction, $\rho^{-1}$ is the dominant eigenvalue.

The derivative with respect to $z$ of the scalar equation is $dE_d(z)>0$. Implicit differentiation near $d=1$ gives
\[
 L_{321}=-\frac{z'(1)}{\rho}
 =\frac{\int_0^\rho(1-t)E(t)\,dt}{\rho E(\rho)}
 =\frac{1-E(\rho)}{\rho E(\rho)}.
\]
Here the logarithmic derivative of the Perron eigenvalue is the limiting frequency by Proposition~\ref{prop:spectral}; the last identity uses $E'(t)=(t-1)E(t)$. The ascent--descent balance $L_{132}=L_{213}+L_{312}$ together with the sum-to-one identity gives the stated formula for $L_{132}$.

The balance relation determines the sum of the popularities of $213$ and $312$, but not the individual values. To separate them, we use the left and right eigenfunctions in the derivative formula of Proposition~\ref{prop:spectral}. Set $d=1$ and write $t_x=\rho(1-x)$. The right eigenfunction just obtained is, away from $x=y$,
\[
 \phi(x,y)=\begin{cases}
 \rho J(t_x),&x<y,\\
 \rho\bigl(G(t_y)+J(t_x)\bigr),&x>y.
 \end{cases}
\]
For a positive left eigenfunction $\psi$, all three possible triples starting at a descent are allowed. Thus $\psi(x,y)=k(y)$ if $x>y$. For $x<y$, the only allowed outgoing triple has third entry between $x$ and $y$, so $\psi(x,y)=\rho\int_x^y k(u)\,du$. Substitution into the descent equation gives
\[
 k(y)=\rho\int_0^y k(u)\,du+\rho^2\int_y^1(1-u)k(u)\,du.
\]
Differentiating the continuous representative and normalizing $k(1)=1$ gives $k(y)=E(t_y)$. Therefore
\[
 \psi(x,y)=\begin{cases}
 I(t_x)-I(t_y),&x<y,\\ E(t_y),&x>y.
 \end{cases}
\]
To compute the normalization, change variables in the two triangles of the unit square. Using $G(0)=1$, $G(\rho)=0$ and $J=-G'$, we obtain
\begin{align*}
 \rho\langle\phi,\psi\rangle
 &=\int_0^\rho J(t)\int_0^t(I(t)-I(s))\,ds\,dt\\
 &\quad+\int_0^\rho E(t)\int_0^t(G(t)+J(s))\,ds\,dt\\
 &=\int_0^\rho E(t)\bigl(1+(2t-1)G(t)\bigr)\,dt\\
 &=\int_0^\rho \bigl(E(t)+(t^2-t)E(t)\bigr)\,dt
 =\rho E(\rho).
\end{align*}
For the third line integrate the first term by parts, since the derivative of $\int_0^t(I(t)-I(s))\,ds$ is $tE(t)$. For the fourth line use $E(t)G(t)=1-I(t)$ and integrate by parts with the primitive $t^2-t$; both boundary terms vanish. The last integrand is $(tE(t))'$. This proves $\langle\phi,\psi\rangle=E(\rho)$.

Let $T_{312}$ be the incoming-triple operator restricted to pattern $312$. Its integration region in the numerator of Proposition~\ref{prop:spectral} is $x<y<u$, where $(u,x,y)$ is the triple. After the substitution $(r,s,t)=(t_u,t_y,t_x)$,
\begin{align*}
 \langle T_{312}\phi,\psi\rangle
 &=\frac1{\rho^2}\int_{0<r<s<t<\rho}
 (G(t)+J(r))(I(t)-I(s))\,dr\,ds\,dt\\
 &=\frac{Q}{\rho^2}.
\end{align*}
The inner integral of $J$ is $1-G(s)$. Dividing by $\lambda(1)\langle\phi,\psi\rangle=E(\rho)/\rho$ proves the formula for $312$, and the balance relation yields $213$.
\end{proof}
For comparison, numerical quadrature gives $\rho=1.4392231170789029\ldots$ and
\begin{center}
\begin{tabular}{lr}\toprule Pattern & Integral-formula value (rounded)\\\midrule
132 & 0.327296617407089771\\
213 & 0.254918447543681538\\
312 & 0.072378169863408233\\
321 & 0.345406765185820457\\\bottomrule\end{tabular}
\end{center}
These approximations lie within the rational intervals of Section~\ref{sec:cert}.

The equation for the unweighted root agrees with the enumeration system of Elizalde and Noy \cite[Thm.~5.1]{EN2003}. Proposition~\ref{prop:spectral} and Theorem~\ref{thm:13integral} give the radius of convergence of $\sum_{n\ge0}a_nz^n/n!$ directly. The weighted equation and eigenfunctions derived above provide the individual pattern frequencies.

\subsection{An explicit variance coefficient}\label{sec:13variance}
The weighted root equation in Subsection~\ref{sec:13means} gives more than the mean number of decreasing triples. Differentiating twice with respect to the logarithm of the weight gives an explicit variance coefficient. The same coefficient determines the leading variance of the count of $132$ and its covariance with the count of $321$.

Retain the notation $\rho,E,I$ and $L_{321}$ from Subsection~\ref{sec:13means}.
\begin{proposition}\label{prop:13variance}
For Class 13, set $\eta=E(\rho)$. Then
\[
\operatorname{Var}(N_{321})=n\tau^2+O(1),\qquad
\tau^2=L_{321}^2-\frac1\rho+\frac{\rho-1}{\rho\eta^2}>0,
\qquad
\frac{N_{321}-nL_{321}}{\sqrt n}\xrightarrow{d}\mathcal N(0,\tau^2).
\]
\end{proposition}
\begin{proof}
Let $z(d)$ be the positive root of
$F(d,z)=d\int_0^z\exp(t^2/2-dt)\,dt-1=0$ near $d=1$.
At $d=1,z=\rho$, integration of $E'=(t-1)E$ and $(tE)'=(t^2-t+1)E$ gives
\[
\int_0^\rho tE(t)\,dt=\eta,\qquad
\int_0^\rho t^2E(t)\,dt=(\rho+1)\eta-1.
\]
Thus $F_z=\eta$, $F_d=1-\eta$, $F_{dd}=(\rho-1)\eta-1$, $F_{zd}=(1-\rho)\eta$ and $F_{zz}=(\rho-1)\eta$.
Twice differentiating $F(d,z(d))=0$ yields
\[
z_d(1)=1-\eta^{-1},\qquad z_{dd}(1)=\eta^{-1}-(\rho-1)\eta^{-2}.
\]
With $d=\exp(\theta)$, the second derivative of $z(\exp(\theta))$ at zero is $1-(\rho-1)\eta^{-2}$. The pressure for $N_{321}$ is $-\log z(\exp(\theta))+\log\rho$. Its second derivative is exactly $\tau^2$ above, so the variance expansion and Gaussian limit follow from Theorem~\ref{thm:clt}.

Positivity follows from Theorem~\ref{thm:covariance-rank}, since the limiting covariance of $(N_{312},N_{321})$ is positive definite. To certify the numerical value, the rational bounds on $\lambda(1)$ give rational bounds on $\rho=1/\lambda(1)$. On this interval $1<\rho<3/2$ and $\rho^2/2-\rho\in[-1,0]$. The degree-61 and degree-60 Taylor sums for the exponential bound it from below and above, respectively. Outward rational interval arithmetic in the displayed formula gives
\[
0.1085065009755635576475554
\ \le\ \tau^2\ \le\
0.1085065009755635576475555.
\]
The exact rational computation, including the Taylor sums and interval operations, is reproduced in Appendix~\ref{app:certcode}. The strict positivity of the analytic variance does not depend on this numerical enclosure.
\end{proof}
The boundary-balance vector in Class 13 and the all-ones vector are null vectors of $\Sigma$. Their sum is $(2,0,0,1)$ in the order $(132,213,312,321)$. Hence $2\Sigma_{132,321}+\Sigma_{321,321}=0$ and $2\Sigma_{132,132}+\Sigma_{132,321}=0$. The covariance expansion of Theorem~\ref{thm:clt} now gives
\[
\operatorname{Var}(N_{132})=\tfrac14 n\tau^2+O(1),\qquad
\operatorname{Cov}(N_{132},N_{321})=-\tfrac12 n\tau^2+O(1).
\]

\section{Rational certificates from Bernstein coefficients}\label{sec:cert}
Proposition~\ref{prop:spectral} expresses the limiting popularities as derivatives of the logarithm of an eigenvalue. A numerical approximation to that eigenvalue alone does not give a rigorous bound on a popularity. By convexity, bounds on the eigenvalue at three nearby weight values suffice. We obtain these bounds by comparing the coefficients of consecutive powers of the operator.

Throughout this section, $B$ is one of the forbidden sets in Classes 12--15. Let $P$ be a subset of permitted patterns, let $t>0$, and give every occurrence in $P$ weight $t$ and every other permitted occurrence weight $1$. Let $T(t)$ be the associated transfer operator and $\lambda(t)>0$ its Perron eigenvalue. For an integer $n\ge2$ and $i,j\in[n]$, let $A_n(i,j;t)$ be the sum of the weights of the permutations in $A_n(B)$ whose last two entries have ranks $(i,j)$, and set $A_n(i,i;t)=0$. This is a polynomial in $t$ with nonnegative integer coefficients. Put $m=n-2$. On the triangle $x<y$ the following polynomial identity holds:
\begin{equation}\label{eq:bern}
(T(t)^m1)(x,y)=\sum_{i<j} A_n(i,j;t)\frac{x^{i-1}(y-x)^{j-i-1}(1-y)^{n-j}}{(i-1)!(j-i-1)!(n-j)!}.
\end{equation}
For $x>y$ one sums over $i>j$, with the three lengths given by $y$, $x-y$ and $1-x$. To see the formula when $x<y$, fix the last two values at $x,y$. If their ranks are $i,j$, then $i-1$ earlier values lie below $x$, $j-i-1$ lie between $x$ and $y$, and $n-j$ lie above $y$. For each fixed rank permutation the volume of the corresponding region is the product of three simplex volumes, giving the factorials in \eqref{eq:bern}. Summing over all such permutations gives the formula. For example, when $n=4$ and $(i,j)=(2,4)$, the occupancies are $(1,1,0)$, and the corresponding monomial is $x(y-x)$. For three nonnegative interval lengths $u_1,u_2,u_3$ with sum one, the Bernstein basis of degree $m$, indexed by nonnegative integers $\alpha_1,\alpha_2,\alpha_3$ with sum $m$, consists of
\[
\frac{m!}{\alpha_1!\alpha_2!\alpha_3!}u_1^{\alpha_1}u_2^{\alpha_2}u_3^{\alpha_3},
\qquad \alpha_1+\alpha_2+\alpha_3=m.
\]
Taking $(u_1,u_2,u_3)=(x,y-x,1-y)$, the coefficient indexed by the three occupancies is therefore $A_n(i,j;t)/m!$.

\begin{theorem}[Finite Perron certificates]\label{thm:bern}
Let $n\ge3$. For every distinct pair $(i,j)$ in $[n]^2$, set $s=\min(i,j)$, $u=\max(i,j)$ and
\begin{align*}
D_n(i,j;t)={}&(s-1)A_{n-1}(i-1,j-1;t)\\
&+(u-s-1) A_{n-1}(i-\mathbf1_{i=u},j-\mathbf1_{j=u};t)\\
&+(n-u)A_{n-1}(i,j;t),
\end{align*}
where terms with zero multiplier are omitted. Define $\ell_n(t)$ and $u_n(t)$ to be the minimum and maximum of $A_n(i,j;t)/D_n(i,j;t)$ over pairs with positive denominator. For Classes 12--15,
\[
\ell_n(t)\le \lambda(t)\le u_n(t).
\]
\end{theorem}
\begin{proof}
Degree elevation multiplies each Bernstein coefficient of degree $m-1$ by the corresponding occupancy divided by $m$ and sums over its three predecessors. This follows by multiplying the homogeneous polynomial by $x+(y-x)+(1-y)=1$. After multiplication by $m!$, the elevated coefficients are precisely $D_n$. The coefficients of $T(t)^m1$ in the same scaled basis are $A_n$. The coefficient $D_n(i,j;t)$ is the weighted count of permutations with the prescribed last two ranks whose suffix of length $n-1$ is allowed, with no constraint on the first triple. Indeed, insert the first rank in any of the three bins, which gives exactly the three terms defining $D_n$. The full weight is at most $\max(1,t)$ times the suffix weight (and zero when the first triple is forbidden). Thus $A_n\le\max(1,t)D_n$ coefficientwise, so $D_n=0$ implies $A_n=0$. All Bernstein basis functions are nonnegative. Hence
\[
\ell_n T(t)^{m-1}1\le T(t)^m1\le u_n T(t)^{m-1}1
\]
almost everywhere. This is the Collatz--Wielandt comparison applied to the nonnegative test function $T(t)^{m-1}1$. Pair the inequality with the strictly positive left Perron eigenfunction. Its pairing with $T(t)^{m-1}1$ is positive, so division gives the result. Pairs with denominator zero contribute zero to both sides.
\end{proof}
If $t=a/q$ for positive integers $a,q$, one may use integer weights $a$ for the marked patterns and $q$ for the others. Every weight at length $n$ is thereby multiplied by $q^{n-2}$; the resulting coefficient ratios must therefore be divided by $q$. Cross multiplication gives exact extrema. The rank algorithm in Appendix~\ref{app:computation} uses $O(N^3)$ integer operations to compute the arrays through length $N$. This is an arithmetic-operation bound, not a bit-complexity bound. The intersection of intervals from different lengths is again an enclosure.

\begin{theorem}[Finite popularity certificates]\label{thm:popcert}
Let $0<h<1$ be rational, and suppose that $[l_0,u_0]$, $[l_-,u_-]$, $[l_+,u_+]$ enclose $\lambda(1)$, $\lambda(1-h)$, $\lambda(1+h)$, with $l_0>0$. Then the total popularity $L_P=\sum_{p\in P}L(B,p)$ obeys
\begin{equation}\label{eq:popbounds}
\max\left(0,\frac{1-h}{h}\left(1-\frac{u_-}{l_0}\right)\right)
\le L_P\le
\min\left(1,\frac{1+h}{h}\left(\frac{u_+}{l_0}-1\right)\right).
\end{equation}
\end{theorem}
\begin{proof}
For this proof, write $Z_n(\theta)$ for $Z_n(\boldsymbol\theta)$ with $\theta_p=\theta$ for $p\in P$ and $\theta_p=0$ otherwise. For every $n\ge2$, the function $n^{-1}\log Z_n(\theta)$ is convex on the real line by H\"older's inequality. Its pointwise limit is $g(\theta)=\log\lambda(e^\theta)$, by the positive spectral asymptotics for the weighted operators. Thus $g$ is convex, and Proposition~\ref{prop:spectral} gives $g'(0)=L_P$. The two secant slopes through zero bracket $g'(0)$. For a positive number $r$, $1-1/r\le\log r\le r-1$. Also $-\log(1-h)\le h/(1-h)$ and $\log(1+h)\ge h/(1+h)$. If $l_0/u_-\le1$ use the trivial lower bound zero. Otherwise the lower slope is at least $(1-u_-/l_0)(1-h)/h$. Monotonicity of the weights gives $u_+\ge\lambda(1+h)\ge\lambda(1)\ge l_0$, so the upper slope is bounded as asserted. The trivial upper bound one follows because at most one pattern in $P$ occurs at a given position.
\end{proof}
For the intervals below we take $h=10^{-14}$ and intersect the coefficient bounds at lengths $20,40,60,80,N$. For Classes 12 and 14 we use $N=100$; for Classes 13 and 15, $N=120$. In Class 13, $L_{213}=L_{132}-L_{312}$ and $L_{321}=1-2L_{132}$. In Class 14, the marked total for $\{123,321\}$ is split in half by complementation. In Class 15 the remaining two popularities equal $(1-L_{123}-L_{321})/2$. These exact identities give the following rational intervals, rounded outward.
\begin{center}\small
\begin{tabular}{clrr}\toprule
Class & Pattern(s), each & Lower bound & Upper bound\\\midrule
13 & 132 & 0.327296617407085634 & 0.327296617407093909\\
13 & 213 & 0.254918447543674935 & 0.254918447543688141\\
13 & 312 & 0.072378169863405767 & 0.072378169863410699\\
13 & 321 & 0.345406765185812183 & 0.345406765185828731\\
14 & 123,321 & 0.271780652172887817 & 0.271780652172892553\\
14 & 132,312 & 0.228219347827107447 & 0.228219347827112183\\
15 & 123 & 0.398284357545696633 & 0.398284357545703104\\
15 & 231,312 & 0.269177769128319600 & 0.269177769128323564\\
15 & 321 & 0.063360104197656238 & 0.063360104197657696\\
\bottomrule\end{tabular}\end{center}
The marked-total intervals all have width less than $10^{-14}$ before outward decimal rounding. Linear combinations can increase the width. As a control, the Class 12 interval for $L_{321}$ is $[0.405284734569347800,0.405284734569354372]$ and contains $4/\pi^2$, as independently checked using rational alternating-series bounds in Machin's formula for $\pi$. Appendix~\ref{app:certcode} contains executable integer and rational arithmetic verifying these enclosures. The finite bounds do not require a general convergence theorem for Bernstein ratios. Appendix~\ref{sec:det} gives a separate arbitrary-accuracy construction.

\section{Single forbidden triples and the complete length-three picture}\label{sec:singletons}
To complete the length-three classification, it remains to consider the classes with fewer than two forbidden triples. For a single forbidden triple, the spectral gap follows from the positive kernels already constructed, rather than from a new analysis of the operator.

Reversal and complementation preserve consecutive occurrences under relabeling. There are two symmetry types of singleton forbidden sets: a monotone triple (representative $123$) and a nonmonotone triple (representative $132$). In each case, the unweighted operator dominates a positivity-improving-power operator from Proposition~\ref{prop:spectral}: the Class 13 operator if $123$ is forbidden, and the Class 15 operator if $132$ is forbidden. The same domination argument works under positive weights, since all permitted weights of the smaller operator have a positive minimum. The Perron argument, analytic perturbation, Bernstein bounds and cyclic determinant formulas therefore apply to both singleton types. Every permitted triple has strictly positive limiting popularity. The empty forbidden set has limiting popularity $1/6$ for every triple by uniform ranks; its finite mean divided by $n$ is $\max\{n-2,0\}/(6n)$ for $n\ge1$. Theorem~\ref{thm:covariance-rank} gives three independent fluctuating coordinates for each singleton. For comparison, \cite[Theorem~7.1]{Schubr} gives exact singleton profiles, including $L_{321}=\sqrt3/\pi-1/3$ when $123$ is forbidden. The following independent bounds give certified values for the single-pattern question in \cite[Sec.~5]{HK2026}.

The following intervals use $n=80$ and $h=10^{-10}$ in the Bernstein procedure, applied separately to every permitted pattern. All arithmetic in the enclosures is rational; decimal endpoints are rounded outward.
\begin{center}\small
\begin{tabular}{clrr}\toprule
Forbidden & Permitted & Lower bound & Upper bound\\\midrule
123 & 132,213 (each) & 0.259202148296 & 0.259202148334\\
    & 231,312 (each) & 0.131800070629 & 0.131800070653\\
    & 321 & 0.217995562067 & 0.217995562110\\\midrule
132 & 123 & 0.314483893674 & 0.314483893727\\
    & 213 & 0.109375532502 & 0.109375532521\\
    & 231 & 0.285792359023 & 0.285792359065\\
    & 312 & 0.176416826518 & 0.176416826547\\
    & 321 & 0.113931388200 & 0.113931388224\\\bottomrule
\end{tabular}
\end{center}
Combining these cases with \cite[Table~1]{HK2026}, whose five open rows are treated here, proves existence for every forbidden subset of $S_3$ whose avoidance class is nonempty for arbitrarily large lengths. If exactly one triple is allowed, arbitrarily long permutations exist only when that triple is monotone. Every nonmonotone triple has different standardized length-two prefix and suffix, so two occurrences cannot occupy consecutive windows. The empty allowed set has no permutations of length 3 or more. Prefix closure ensures that nonemptiness for arbitrarily large lengths implies nonemptiness for every length. Eventually empty classes are excluded because their normalized mean is undefined; the full eighteen-row table is reproduced in the proof of Theorem~\ref{thm:minimal}.

\section{Zero-popularity deletion and the minimum counterexample length}\label{sec:counterexample}
Conjecture 5.1 of Hassler and Kirgizov \cite{HK2026} asserts, for patterns of any fixed length $m$, that adding a forbidden pattern with limiting popularity zero does not change any limiting popularity. The repository \cite{Blair2026} gives a Lean formalization of a counterexample of length five and refers to an earlier report \cite{Artun2026}. We give a family of examples for all $m\ge4$ and use the classification for $m\le3$ to determine the minimum length. Here $N_p$ and $L(B,p)$ refer to patterns of length $m$ as defined in the introduction.
\begin{theorem}\label{thm:counter}
Fix $m\ge4$. Let $U=12\cdots m$, $D=m\cdots21$ and $P=23\cdots m1$. Define $\mathcal A_n$ to consist of permutations with every consecutive length-$m$ pattern in $\{U,D,P\}$, and $\mathcal B_n$ to consist of those with every such pattern in $\{U,D\}$. Write $L_{\mathcal A}(p)$ and $L_{\mathcal B}(p)$ for their limiting mean frequencies, normalized by $n$ as in the introduction. For $n\ge m$ put $k=n-m+1$. Then
\[
\begin{array}{c|rrrr}
 &\text{size}&\text{total }N_U&\text{total }N_D&\text{total }N_P\\\hline
\mathcal A_n&k+2&k^2&k&k\\
\mathcal B_n&2&k&k&0
\end{array}
\]
In particular $L_{\mathcal A}(P)=0$ but $L_{\mathcal A}(U)=1\ne1/2=L_{\mathcal B}(U)$. Thus this family violates the conjecture.
\end{theorem}
\begin{proof}
Two successive windows share $m-1$ entries, so the standardization of the suffix of the first must agree with that of the prefix of the next. The standardized length-$(m-1)$ suffix of $P$ is $23\cdots(m-1)1$. It is nonmonotone for $m\ge4$. The corresponding prefixes of $U,D,P$ are respectively increasing, decreasing, and increasing. Thus a window of type $P$ cannot be followed by any allowed window and can occur at most once, in the final position. In the absence of $P$, consecutive windows cannot switch between $U$ and $D$, because their length-$(m-1)$ overlap cannot be both increasing and decreasing. Hence the only permutations without $P$ are the two monotone ones. If the final window is $P$ and at least one previous window exists, its predecessor must be $U$, and all preceding windows are $U$ as well. The same conclusion that the first $n-1$ entries increase holds directly for $n=m$. The last entry must be smaller than all of the preceding $m-1$ entries, so it may be any rank $1,\ldots,n-m+1$. Each such rank determines a unique permutation, with $k-1$ occurrences of $U$ and one of $P$. Adding the two monotone permutations gives the table. Dividing the totals by $n$ times the corresponding size proves the claimed limits. All forbidden patterns other than $P$ are the same for both classes, and the class sizes are positive at every length, as required in the conjecture.
\end{proof}
For comparison, the allowed set $\{U,D,P'\}$ with $P'=(m-1)m(m-2)\cdots1$ gives a different witness. The standardized prefix of $P'$ of length $m-1$ is nonmonotone, while its suffix is decreasing. Hence $P'$ can occur only in the first window, after which every window is $D$. The first two entries then exceed all later entries, which decrease, and are themselves increasing. Thus the only additional permutation beyond the two monotone ones is $(n-1)n(n-2)\cdots1$. The three total counts for $(U,D,P')$ are $(k,2k-1,1)$, giving limiting frequencies $(1/3,2/3,0)$, changed by deletion of $P'$ to $(1/2,1/2,0)$. At $m=4$ the comparison pattern is $3421$, the reversal of $1243$ in the three-permutation example recorded in \cite{IIS}. The earlier report cited in \cite{Artun2026} concerns a counterexample; its precise construction and priority have not been independently verified here.

For the family in Theorem~\ref{thm:counter}, at $m=4$ the allowed patterns are $1234,4321,2341$. The mechanism is a change in relative weights of two families: the probability of avoiding $P$ within $\mathcal A_n$ is $2/(k+2)$, so conditioning on its absence retains both monotone families equally even though one had vanishing probability before conditioning.

\begin{theorem}[Minimal counterexample length]\label{thm:minimal}
Using the popularity classification of \cite[Table~1]{HK2026}, including the Class 7 result of \cite{BBK2021}, and the results above, Conjecture 5.1 holds for $m\le3$ whenever the original avoidance class is nonempty for arbitrarily large lengths. Therefore the counterexample at $m=4$ has minimal pattern length.
\end{theorem}
\begin{proof}
For $m=1$ the only nonempty class permits the unique pattern, whose normalized frequency is 1. For $m=2$, if both patterns are allowed their frequencies are $1/2$ by uniform ranks; if just one is allowed its frequency is 1. There is no permitted pattern of zero limiting frequency in any of these cases.

For $m=3$, the classes with at most one forbidden pattern were treated in Section~\ref{sec:singletons}, as were the classes with at most one permitted pattern. The remaining cases have two, three or four allowed patterns. Up to reversal and complementation they are precisely the eighteen classes of \cite[Table~1]{HK2026}. All originally solved popularities are taken from that table (including Classes 11 and 17 proved in \cite{HK2026} and Class 7 from \cite[Remark~3.8]{BBK2021}), while Theorem~\ref{thm:10} gives the vanishing frequency in Class 10 and Proposition~\ref{prop:spectral} excludes any other newly solved vanishing frequency. Class 7 is the complement of the faro class in \cite[Remark~3.8]{BBK2021}: complementation sends its vanishing $123$ frequency to the vanishing $321$ frequency in Class 7.

The table below records the data needed for this argument. Values in previously resolved rows are those of \cite[Table~1]{HK2026}; the Class 10 row uses Theorem~\ref{thm:10}; the plus signs use Proposition~\ref{prop:spectral} (see Table~\ref{tab:main}, with rounding in Classes 13--15). A dash is a forbidden pattern, and NA denotes eventual emptiness. The final column counts distinct images of the allowed set under the identity, reversal $R$, complementation $C$ and their composition $RC$.
\begin{center}\begin{minipage}{\textwidth}\centering\small
\captionof{table}{The complete eighteen-class data used for the length-three deletion argument.}\label{tab:classification}
\begin{tabular}{crrrrrrr}\toprule
Class & 123 & 132 & 213 & 231 & 312 & 321 & Orbit size\\\midrule
1 & -- & -- & $1/2$ & $1/2$ & -- & -- & 2\\
2 & -- & -- & -- & $0$ & -- & $1$ & 4\\
3 & $1/2$ & -- & -- & -- & -- & $1/2$ & 1\\
4 & -- & -- & NA & -- & NA & -- & 2\\
5 & $1$ & -- & -- & $0$ & -- & -- & 4\\
6 & -- & -- & -- & $1/2$ & $1/2$ & -- & 2\\
7 & -- & -- & -- & $1/2$ & $1/2$ & $0$ & 2\\
8 & -- & -- & $0$ & -- & $0$ & $1$ & 4\\
9 & $1/2$ & -- & -- & -- & $0$ & $1/2$ & 4\\
10 & -- & -- & $1/2$ & $1/2$ & -- & $0$ & 4\\
11 & -- & -- & $1/4$ & $1/2$ & $1/4$ & -- & 4\\
12 & -- & $+$ & $+$ & -- & -- & $+$ & 2\\
13 & -- & $+$ & $+$ & -- & $+$ & $+$ & 4\\
14 & $+$ & $+$ & -- & -- & $+$ & $+$ & 2\\
15 & $+$ & -- & -- & $+$ & $+$ & $+$ & 2\\
16 & -- & $1/4$ & $1/4$ & $1/4$ & $1/4$ & -- & 1\\
17 & -- & -- & $1/4$ & $1/2$ & $1/4$ & $0$ & 4\\
18 & $1/2$ & -- & $0$ & -- & $0$ & $1/2$ & 2\\
\bottomrule\end{tabular}
\end{minipage}\end{center}
The allowed sets of the rows are pairwise inequivalent: one may standardize each by taking the lexicographically least sorted list among its four images. The orbit sizes sum to $\binom62+\binom63+\binom64=50$, the number of subsets of $S_3$ of sizes two, three or four. Thus the rows exhaust all such sets, including the eventually empty Class 4. In particular the zero entries in nonempty rows are exactly the ten deletions in the next table.

In the following table, $R$ and $C$ denote reversal and complementation, applied to the patterns of the indicated target class. A single monotone pattern has frequency 1. The class numbers are those of the original article.
\begin{center}\small
\captionof{table}{Every permitted zero-popularity pattern and the class obtained by forbidding it.}\label{tab:deletions}
\begin{tabular}{cll}\toprule
Original class & Deleted permitted zero pattern & Resulting allowed class\\\midrule
2 & 231 & only 321\\
5 & 231 & only 123\\
7 & 321 & 6\\
8 & 213 & $RC(2)$\\
8 & 312 & $C(5)$\\
9 & 312 & 3\\
10 & 321 & 1\\
17 & 321 & 11\\
18 & 213 & 9\\
18 & 312 & $R(9)$\\\bottomrule
\end{tabular}
\end{center}
These are all the nontrivial deletions by the preceding table. In each row the known or newly proved popularities of the target equal those of the original class after applying the stated map. Thus each deletion preserves all frequencies; the forbidden and removed patterns retain frequency zero. Deleting a pattern already forbidden does nothing. This proves the result for length 3. Theorem~\ref{thm:counter} proves failure at length 4.
\end{proof}

The counterexample class has only linear growth. Its overlap graph, whose vertices are the permitted length-$m$ patterns and whose directed edges join compatible length-$(m-1)$ suffixes and prefixes, is reducible. If a transfer operator has a strictly positive compact power, the derivative formula in Proposition~\ref{prop:spectral} (with the analogous length-$m$ operator) gives positive popularity for every allowed pattern. The conjecture has no nontrivial zero-popularity premise in that regime. A refined question is whether deletion of a zero-popularity pattern preserves the other limits under additional growth or structural assumptions. Class 10 has spectral radius zero and superexponential enumeration growth, and the deletion property does hold there: forbidding $321$ leaves Class 1 of \cite{HK2026}, with both remaining frequencies $1/2$. The exponential-size example in \cite[Example~3.3]{EP} has $2^{n-2}+1$ members, so an exponential lower bound alone cannot ensure preservation.

\section{Discussion}
The five rows of Table~\ref{tab:main} exhibit two sources of slow convergence. In Class~10 the frequency of $321$ itself is of order $1/\log n$. In the other four rows the first correction comes from the ends of the word. Endpoint effects can also survive on the scale of individual probabilities, as Proposition~\ref{prop:parity} shows. For applications of Theorem~\ref{thm:lattice}, one can choose a projection by solving the integer balance equations before doing any spectral calculation.

Our estimates in Class~10 do not determine a multiplicative equivalent of $a_n$ or the centered fluctuations of the deficit. For larger windows, it would be useful to know which parts of the rank and lattice argument survive when different pairs of endpoint tuples require bridges of different lengths. For deletion, a natural test case is a superexponentially growing class with zero spectral radius and a permitted pattern of zero limiting frequency. Does deletion preserve the other limits whenever they exist in both classes under these assumptions? Existence itself can fail for longer patterns \cite{Blair2026,EP}.
\paragraph{Data and code.} The exact certificate recurrence and complete executable verification are in Appendices~\ref{app:computation} and~\ref{app:certcode}. The accompanying computational archive provides the short replacement checks, additional cyclic coefficients, mixed moments and numerical illustrations; it is not needed for the rational enclosures proved here. The determinant and scalar-series constructions give algorithms for arbitrary precision, while the decimal enclosures in the paper use finite Bernstein bounds. Higher-precision quadrature and the associated scripts are supplied as numerical illustrations.

\appendix
\section{An entire characteristic function from cyclic permutations}\label{sec:det}
Section~\ref{sec:cert} bounds the Perron eigenvalue without solving its eigenvalue equation. We now give an independent characterization of its reciprocal fourth power as a zero of an entire function. The cyclic trace identity of Ehrenborg \cite{E2016}, together with the Fredholm determinant expansion \cite{Simon2005}, expresses the coefficients of this function in terms of finite weighted counts of cyclic permutations. Its series tails admit factorial bounds.

Retain the marked set $P\subseteq S_3\setminus B$ and the operator $T(t)$ from Section~\ref{sec:cert}, now allowing $t\in\mathbb C$. For $n\ge4$, let $C_n(B,P;t)$ be the weighted sum over permutations of length $n$ whose $n$ triples, read cyclically (indices modulo $n$), all avoid $B$. The weight is $t$ raised to the number of cyclic triples of order in $P$. Define rational polynomials $d_0(t)=1$ and, recursively for $j\ge1$,
\begin{equation}\label{eq:detrec}
 d_j(t)=-\frac1j\sum_{r=1}^j\frac{C_{4r}(B,P;t)}{(4r)!}d_{j-r}(t),\qquad F(z,t)=\sum_{j\ge0}d_j(t)z^j.
\end{equation}
In this section $z$ is the determinant variable (the reciprocal fourth power of an eigenvalue). Let $z_*$ denote the smallest positive zero of $F(z,1)$; the next theorem proves that it exists. Subscripts on $F$ denote partial derivatives.
\begin{theorem}\label{thm:det}
For Classes 12--15 the series $F$ is entire in both variables, $z_*$ exists and is a simple zero, and
\begin{equation}\label{eq:detpop}
L_P=\frac{F_t(z_*,1)}{4z_* F_z(z_*,1)}.
\end{equation}
Both the root and the ratio in \eqref{eq:detpop} can be approximated with rigorous error bounds to arbitrary prescribed precision by rational coefficient computations. In particular, the frequencies in Classes 13--15 are characterized by zeros and derivatives of an explicitly specified entire function.
\end{theorem}
\begin{proof}
We use the cyclic trace identity of Ehrenborg \cite{E2016}, with the following direct trace-class justification for the powers used here. The kernel of $T(t)^2$ on two pairs of variables is the product of the two consecutive triple weights; it is Hilbert--Schmidt, and $T(t)^4$ is trace class. For any $r\ge1$, write $T(t)^{4r}$ as the product of two Hilbert--Schmidt integral operators (for example $T(t)^2$ and $T(t)^{4r-2}$). Writing $\operatorname{tr}$ for the trace, the trace-of-product formula integrates their kernels with the pairs interchanged. Expanding the iterated kernels and applying Fubini gives the integral of the product of the $4r$ cyclic triple weights over $[0,1]^{4r}$. Distinct rank order regions each have volume $1/(4r)!$, so
\[\operatorname{tr}(T(t)^{4r})=C_{4r}(B,P;t)/(4r)!.\]
Computing the trace of a product of Hilbert--Schmidt operators justifies the identity without assigning pointwise diagonal values to an $L^2$ kernel.

By the trace-class Fredholm determinant expansion \cite[Ch.~3]{Simon2005}, $\det(I-zT(t)^4)$ has logarithm $-\sum_{r\ge1}z^r\operatorname{tr}(T(t)^{4r})/r$ near zero. Differentiation with respect to $z$ and comparison of coefficients gives \eqref{eq:detrec}. Write $\|\cdot\|_1$ for the trace norm and $\|\cdot\|_2$ for the Hilbert--Schmidt norm. Since
\[\|T(t)^4\|_1\le\|T(t)^2\|_2^2\le M(t):=\max(1,|t|)^4,\]
exterior-power bounds give $|d_j(t)|\le M(t)^j/j!$. This proves normal convergence on compact subsets of $\mathbb C^2$, identifies $F$ with the determinant everywhere, and bounds the tails. For example, if $R M(t)<J+2$, the tail on $|z|\le R$ after degree $J$ is bounded by
\[\frac{(RM(t))^{J+1}}{(J+1)!}\frac1{1-RM(t)/(J+2)}.\]
The same argument after differentiation bounds the $z$ derivative; Cauchy's estimate on $|t-1|=\delta$ gives $|d_j'(1)|\le(1+\delta)^{4j}/(\delta j!)$ for the $t$ derivative. All estimates can be made rational for rational parameters.

At $t=1$, the Perron eigenvalue $\lambda(1)$ is simple and strictly dominates the rest of the spectrum in modulus. The spectral mapping theorem gives $\lambda(1)^4$ as the simple, strictly dominant eigenvalue of $T(1)^4$. Thus the smallest-modulus determinant zero is $z_*=\lambda(1)^{-4}>0$, and it is simple. The local analytic zero is $z(t)=\lambda(t)^{-4}$. Differentiating $F(z(t),t)=0$ gives $\lambda'(1)/\lambda(1)=F_t/(4z_*F_z)$, equal to $L_P$.

All coefficients and their derivatives at 1 are rational and computable from finite enumerations. The factorial tail bounds allow rigorous interval evaluation on any compact real interval. The smallest positive zero can be isolated to any precision: search rational intervals with a strict sign change across their endpoints and with positivity certified on the compact interval from 0 to the left endpoint. Uniform convergence and the simple zero ensure that such certificates exist for arbitrarily small intervals. A dovetailed search over rational endpoint pairs, truncation degrees and interval subdivisions eventually finds such an interval. Positivity on the compact interval preceding it can be certified by polynomial interval evaluation and the tail estimate. Termination follows from continuity, positivity before the first zero and the change of sign at the simple zero. Finally $F_z(z_*,1)\ne0$, so interval evaluation of the derivatives and the ratio also terminates to any prescribed precision. The decimal enclosures in this paper, however, use the Bernstein method of Section~\ref{sec:cert}.
\end{proof}

\section{Class 14: a scalar characteristic series}\label{sec:14}
For Class 14, Aldred, Atkinson and McCaughan \cite[Sec.~3.1]{AAM2010} give the numerical growth rate $0.601730727943943$ for the reversed class. The frequencies require information about how this growth rate changes with the pattern weights. Complementation exchanges the two monotone triples and the two permitted turns, so one weight per pair suffices. We use this symmetry to reduce the weighted eigenvalue equation to a scalar characteristic equation. The reduction has three stages: eliminate the two-coordinate eigenfunction, isolate the symmetric part of the resulting one-variable equation, and express its rank-one part through a scalar zero. The series definitions below supply the needed kernel properties directly.

Let $B=\{213,231\}$. Assign weight $a$ to each monotone triple ($123,321$) and $b$ to each permitted turn ($132,312$). Write $T$ for this weighted transfer operator, and assume first that $a,b>0$.

The Perron eigenfunction is bounded since $T^2$ has a bounded kernel, and invariant under complementation since complementation commutes with $T$ and the positive Perron eigenspace is one-dimensional. Let
\[
\mathcal H_+=\{f\in L^2([0,1]^2):f(1-x,1-y)=f(x,y)\text{ a.e.}\}
\]
be the closed complement-invariant subspace. Define $V:\mathcal H_+\to\mathcal H_+$ and $C:\mathcal H_+\to L^2(0,1)$ by
\[(Vf)(x,y)=\int_{\min(x,y)}^{\max(x,y)} f(u,x)\,du,\qquad (Cf)(x)=a\int_0^x f(u,x)\,du+b\int_x^1 f(u,x)\,du.\]
For $h\in L^2(0,1)$ define $E:L^2(0,1)\to\mathcal H_+$ by $(Eh)(x,y)=h(x)$ if $x<y$, and $h(1-x)$ if $x>y$. The maps $C$ and $E$ are bounded by the Cauchy--Schwarz inequality. On $\mathcal H_+$ we have $T=EC-bV$: subtracting the integral between the pinned values removes the forbidden triples $213$ and $231$.

Iterations of $V$ integrate successively nested intervals whose orientation alternates. The resulting region for $k$ integration variables is one ordered simplex in an interval of length $|x-y|$. This follows inductively because each new endpoint is between the last two, which are the endpoints of the current nested interval. Hence $\|V^k\|_{\infty\to\infty}\le1/k!$. Moreover, $V^2$ has an integral kernel bounded by one, so it maps $L^2$ to $L^\infty$ and $\|V^{j+2}\|_{2\to2}\le1/j!$. Thus
\[
\mathcal R_z=(I+zbV)^{-1}=\sum_{k\ge0}(-zb)^kV^k
\]
is entire in $z,b$ on both spaces. For $z\ne0$, the eigenvalue equation $f=zTf$ on $\mathcal H_+$ is equivalent to
\[h=zC\mathcal R_zEh,\quad f=z\mathcal R_zEh,\quad h=Cf\ne0.\]
Define the entire kernels
\begin{align*}
A_z(x,v)&=\sum_{j\ge0}\frac{(zb)^{2j}[v(x-v)]^j}{(j!)^2},\\
B_z(x,v)&=\sum_{j\ge0}\frac{(zb)^{2j+1}v^{j+1}(x-v)^j}{j!(j+1)!},\qquad 0\le v\le x\le1,
\end{align*}
and the integral transform
\[ (H_z h)(x)=\int_0^x\bigl[A_z(x,v)h(v)-B_z(x,v)h(1-v)\bigr]dv.\]
The equation for the one-variable function $h$ is
\begin{equation}\label{eq:class14reduced}
 h(x)=z\bigl[a(H_z h)(x)+b(H_z h)(1-x)\bigr].
\end{equation}
Indeed, for $u<x$, the even iterate $V^{2j}Eh(u,x)$ ($j\ge1$) is the integral of $h(v)$ over $u<v<x$ with density $(v-u)^{j-1}(x-v)^j/((j-1)!j!)$. For $V^{2j+1}$ the integrand is $h(1-v)$ with density $(v-u)^j(x-v)^j/(j!)^2$. These densities result from ordering the integration variables on each side of $v$. Integrating $u$ from 0 to $x$ yields the two series above (the $j=0$ even term is the integral of $h(u)$). Integrating $u$ above $x$ is the complement of the same formula at $1-x$. The factorial bound on the iterates permits termwise integration. This proves \eqref{eq:class14reduced}.

At $a=b=1$, write $\lambda_{14}$ for the Perron eigenvalue and $\rho=1/\lambda_{14}$. The Perron solution of \eqref{eq:class14reduced} occurs at $z=\rho$. The variable $z$ here is the reciprocal of an eigenvalue; Appendix~\ref{sec:det} uses its fourth power. The two kernels are modified Bessel series.

\subsection{A convergent scalar characteristic series}
\label{sec:14scalar}
We now set $b=1$ and retain $a$ as the common weight on the monotone triples. The aim is to express the reciprocal Perron eigenvalue as the zero of a scalar function, rather than as an eigenvalue of the reduced integral operator. Unless stated otherwise, the operators below act on $C([0,1])$ with its supremum norm; we use $\|\cdot\|$ and $\|\cdot\|_\infty$ for the induced operator norm. Write
\[
 (Uf)(x)=f(1-x),\qquad S=(I+U)/2,\qquad \Pi_-=(I-U)/2.
\]
Let $\mathcal E$ and $\mathcal O$ be the symmetric and antisymmetric subspaces for $U$,
respectively. We identify $\mathcal E$ with $C([0,1/2])$ by symmetric extension.
Write $\mathbf1$ for the constant function one. On this space set
\[
 m(f)=2\int_0^{1/2}f(v)\,dv=\int_0^1 f(v)\,dv,\qquad
 Pf=m(f)\mathbf1.
\]
Thus $P$ has rank one and norm one. For a function $u$ and a linear functional $\ell$, write $u\otimes\ell$ for the operator $g\mapsto\ell(g)u$.

Retain $A_z,B_z,H_z$ from the preceding reduction with $b=1$, and write $D_z=A_z-B_z$.
The unweighted characteristic equation is $h=2zSH_zh$, so every solution lies in $\mathcal E$. Define $K_z=2zSH_z|_{\mathcal E}$.

\begin{lemma}[A nonnegative defect]
For real $0\le z\le2$, the kernel $k_z(x,v)$ of $K_z$ on $[0,1/2]$ satisfies
$0\le k_z(x,v)\le2z$, apart from the irrelevant choice of its values on
$v=x$. Moreover, for $\Delta_z=zP-K_z$,
\[
 \Delta_z\ge0,\qquad \|\Delta_z\|_\infty=z-1+e^{-z}=:q(z).
\]
\end{lemma}
\begin{proof}
For $z>0$, folding the two integrals at $1/2$ gives
\[
\frac{k_z(x,v)}z=
\begin{cases}
 D_z(x,v)+D_z(1-x,v),&v<x,\\
 D_z(1-x,v)+D_z(1-x,1-v),&v>x.
\end{cases}
\]
For the first case put $\alpha=x-v$ and $\beta=1-x-v$. Both are
nonnegative, $v\le1/2$, and $\alpha+\beta=1-2v\le1$.
The $j$th summand of each $D_z$ equals the corresponding $A_z$ summand
times $1-zv/(j+1)$, which is nonnegative. To bound the sum from above by
$2$, pair each nonconstant $A_z$ term (index $j+1$) with the preceding
$B_z$ term (index $j$). At $j=0$ their combined difference has sign
$z(\alpha+\beta)-2\le0$. For $j\ge1$ each of the two differences is
nonpositive because $z\alpha/(j+1)\le1$ and $z\beta/(j+1)\le1$.

In the second case put $p=v$, $r=1-v$, $\alpha=r-x$ and $\beta=p-x$.
The constant-minus-linear terms add to $2-z(p+r)=2-z\ge0$.
Every later same-index $A_z-B_z$ term is nonnegative since
$zp/(j+1)$ and $zr/(j+1)$ are at most one for $j\ge1$.
For the upper bound, the first pairing of $A_z$ index $1$ with $B_z$
index $0$ is nonpositive because
\[
 z\{p\alpha+r\beta\}=z(2pr-x)\le z/2\le1=p+r.
\]
All later pairings are nonpositive by $z\alpha/(j+1),
 z\beta/(j+1)\le1$. The factorial bounds ensure absolute convergence of the paired sums.

For the constant function the beta integrals sum explicitly:
\[
 (H_z\mathbf1)(x)=\frac{1-e^{-zx}}z,
 \qquad
 (K_z\mathbf1)(x)=2-e^{-zx}-e^{-z(1-x)},
\]
with the continuous interpretation at $z=0$. Since the defect kernel is
nonnegative,
\[
 \|\Delta_z\|_\infty
 =\max_{0\le x\le1/2}\{z-2+e^{-zx}+e^{-z(1-x)}\}
 =z-1+e^{-z}.
\]
The maximum is attained at $x=0$, by convexity of the two exponentials. At $z=0$ the assertions follow directly from $K_0=0$.
\end{proof}

Let $z_c\in(1,2)$ be the unique solution of $z_c+e^{-z_c}=2$; uniqueness follows because $z+e^{-z}$ is strictly increasing for $z>0$.
For $0\le z<z_c$ put
\[
 Q_z=(I+\Delta_z)^{-1}=\sum_{j\ge0}(-\Delta_z)^j,
 \qquad F(z)=1-zm(Q_z\mathbf1).
\]
The operator series defining the scalar function converges in norm. If $F_J$ denotes truncation
after $j=J$, then
\begin{equation}\label{eq:14scalar-tail}
 |F(z)-F_J(z)|\le \frac{zq(z)^{J+1}}{1-q(z)}.
\end{equation}
The factorization
\[
 I-K_z=(I+\Delta_z)(I-zQ_zP)
\]
shows that $1$ is an eigenvalue of $K_z$ if and only if $F(z)=0$.
A short certificate already places the root in the convergence domain: at $n=8$ and $t=1$ Theorem~\ref{thm:bern} gives $43/74\le\lambda_{14}\le19/30$. In particular $\rho\le74/43<9/5<z_c$; the last inequality follows from $e^{9/5}>5$, by the first four terms of its Taylor series. The sharper certificate below is needed for the explicit complex-neighborhood estimates with marked weights.
\begin{lemma}\label{lem:14location}
At unit weights, the reciprocal Perron eigenvalue of Class 14 satisfies
\[
\frac{277650399502}{167071177397}\le \rho\le
\frac{172957222116}{104073389647}.
\]
In particular $1.66<\rho<1.67$.
\end{lemma}
\begin{proof}
Apply Theorem~\ref{thm:bern} at $n=20$, $t=1$ using the rank recurrence of Appendix~\ref{app:computation}. The exact coefficient-ratio extrema are $104073389647/172957222116$ and $167071177397/277650399502$. Reciprocation and rational cross multiplication give the asserted inequalities. The finite calculation is part of the proof; Appendix~\ref{app:certcode} supplies executable exact arithmetic for these two extrema.
\end{proof}
Since $(1.66,1.67)\subset(0,z_c)$, $F(\rho)=0$; the least positive zero is $\rho=1/\lambda_{14}$.
No smaller positive zero is possible, since it would give an eigenvalue of the transfer operator larger than its spectral radius.
Since $\|\Delta_\rho\|<1$ and $\Delta_z$ is analytic in operator norm, $Q_z$ and $F(z)$ are analytic on a complex neighborhood of $\rho$. The explicit neighborhood used for marked derivatives is given below.

To prove simplicity, return to $\mathcal H_+$. The Perron eigenfunction belongs to this subspace, so $I-zT|_{\mathcal H_+}$ has an inverse with a simple pole at $\rho$. At unit weights, the identity $T=EC-V$ on $\mathcal H_+$ gives
\[
 I-zT=(I+zV)\{I-z(I+zV)^{-1}EC\}.
\]
The resolvent identity for products of two bounded operators and the following rank-one inverse formula relate the pole to the order of the zero:
\[
 (I-K_z)^{-1}=Q_z+\frac{z}{F(z)}
 (Q_z\mathbf1)\otimes(mQ_z).
\]
The inverse $\mathcal R_z=(I+zV)^{-1}$ is entire on $L^2$, as shown above. All two-coordinate inverses below are restricted to $\mathcal H_+$. On $L^2(0,1)$, the identity
\[
 (I-zC\mathcal R_zE)^{-1}=I+zC(I-zT)^{-1}E
\]
therefore gives a pole of order at most one at the Perron root. At $a=1$
the restriction of $I-zC\mathcal R_zE$ to the symmetric subspace is identified with $I-K_z$. Wherever these inverses exist, the restriction of the inverse is therefore identified with $(I-K_z)^{-1}$. The explicit kernels
also show that $K_z:L^2([0,1/2])\to C([0,1/2])$ is bounded and locally
analytic in $z$: a change of an integration endpoint is controlled by the
Cauchy--Schwarz inequality. Thus
\[
 (I-K_z)^{-1}_{C}=I+K_z(I-K_z)^{-1}_{L^2}\big|_{C}
\]
has a pole of order at most one as well. In the rank-one inverse above,
$Q_z\mathbf1$ and $mQ_z$ are nonzero at the root, because $Q_z$ is
invertible. Hence the pole cannot cancel, and the zero of $F$ is simple.

\subsubsection{Marking monotone triples}
Write the four blocks of $H_z$ as
\[
 H_{++}=SH_z|_{\mathcal E},\quad H_{+-}=SH_z|_{\mathcal O},\quad
 H_{-+}=\Pi_-H_z|_{\mathcal E},\quad H_{--}=\Pi_-H_z|_{\mathcal O}.
\]
For $a$ near $1$ set
\begin{align*}
 W(z,a)&=z(a-1)\{I-z(a-1)H_{--}\}^{-1}H_{-+},\\
 K(z,a)&=z(a+1)\{H_{++}+H_{+-}W(z,a)\},\\
 \alpha(z,a)&=z(a+1)/2,\qquad
 \Delta(z,a)=\alpha(z,a)P-K(z,a),\\
 F(z,a)&=1-\alpha(z,a)m\{(I+\Delta(z,a))^{-1}\mathbf1\}.
\end{align*}
These definitions extend $F(z)=F(z,1)$. They involve one-dimensional
integrals and norm-convergent series, without cyclic permutation counts.
Indeed, splitting $h=u+v$ with $u\in\mathcal E$, $v\in\mathcal O$ in
$h=z(aH_zh+UH_zh)$ gives
\[
 u=z(a+1)(H_{++}u+H_{+-}v),\qquad
 v=z(a-1)(H_{-+}u+H_{--}v).
\]
Solving the second equation gives $v=W(z,a)u$, and the first becomes $u=K(z,a)u$. Put $Q=(I+\Delta(z,a))^{-1}$. The latter equation is equivalent to
\[
u=\alpha(z,a)m(u)Q\mathbf1.
\]
For a nonzero solution, $m(u)\ne0$; applying $m$ therefore gives $F(z,a)=0$. Conversely, if $F(z,a)=0$, then $u=Q\mathbf1$ is a nonzero solution, and $v=W(z,a)u$ reconstructs $h=u+v$. These equivalences hold wherever the two inverse operators exist, in particular on the neighborhood established next.

To differentiate the marked characteristic function, we need the inverse series to converge in a complex neighborhood of the root.
The original nested-interval estimate yields
$\|H_z\|,\|\partial_zH_z\|\le e^{|z|}$. Let
$\epsilon=10^{-4}$, $1.66\le\zeta\le1.67$, $|z-\zeta|\le\epsilon$,
and $|a-1|\le\epsilon$. We have $|z|<1.671$ and
$e^{|z|}<5.32$. Thus
\[
 \|W(z,a)\|\le\frac{1.671\cdot5.32\epsilon}
 {1-1.671\cdot5.32\epsilon}<0.000890.
\]
At $(\zeta,1)$ the defect has norm less than $0.86$. Varying $z$
changes it by at most
$\epsilon\{1+2(1+1.671)5.32\}<0.002942$.
Varying $a$ then changes it by at most
\[
 \frac{1.671\epsilon}{2}
 +1.671\cdot5.32\{\epsilon+(2+\epsilon)0.000890\}<0.01681.
\]
Consequently $\|\Delta(z,a)\|<0.89$ throughout this complex neighborhood.
Both inverses are therefore represented by uniformly convergent Neumann
series there. Since $|\alpha|<1.672$, the marked truncation error is at most
$1.672\,(0.89)^{J+1}/0.11$; Cauchy's estimate gives first-derivative errors
at the central point at most $152000\,(0.89)^{J+1}$. 

\subsubsection{The four limiting frequencies}
All objects in the following formula are evaluated at the Perron zero
$z=\rho$ and $a=1$. Put
\[
 Q=(I+\Delta_z)^{-1},\quad w=Q\mathbf1,\quad
 \mathcal B_z=2z^2H_{+-}H_{-+},\quad
 \Delta'_z=\frac{d}{dz}\Delta_z=P-2H_{++}-2z\partial_zH_{++}.
\]
Then
\begin{align*}
 F_z&=-m(w)+z\,m(Q\Delta'_zw),\\
 F_a&=-\frac z2m(Qw)-z\,m(Q\mathcal B_zw).
\end{align*}
To verify the second identity note that $\partial_aW(z,1)=zH_{-+}$,
so $\partial_a\Delta(z,1)=\Delta_z/2-\mathcal B_z$. Differentiate the inverse and use
$\Delta_zw=\mathbf1-w$; the two $m(w)$ terms cancel. The zero $\rho(a)$ continuing $\rho$ is analytic because $F_z(\rho,1)\ne0$. Implicit differentiation and the weighted
Perron theorem give
\begin{equation}\label{eq:14frequencies-scalar}
 L_{123}=L_{321}=\frac{F_a(\rho,1)}{2\rho F_z(\rho,1)},
 \qquad
 L_{132}=L_{312}=\frac12-\frac{F_a(\rho,1)}{2\rho F_z(\rho,1)}.
\end{equation}
The equality in each pair follows from complementation. The series defining $F$ therefore gives all four frequencies from the single root $\rho$.

\subsubsection{Rational polynomial approximants}
To obtain rational approximants with explicit errors, truncate both the kernels and the operator series. Let $H_z^{[M]}$ retain powers of $z$
through $M$ in the kernel series, and let
\[
 \Delta_z^{[M]}=zP-2zSH_z^{[M]}|_{\mathcal E},\qquad
 F_{J,M}(z)=1-zm\left\{\sum_{j=0}^J(-\Delta_z^{[M]})^j\mathbf1\right\}.
\]
Every iterate is a polynomial in $x,z$ with rational coefficients: reflection,
projection, and the integrations in $H_z^{[M]}$ preserve this property.
Thus $F_{J,M}$ is an explicitly computable rational polynomial in $z$.
Put $r=167/100$, $q=86/100$, and
\[
 \epsilon_M=
 \frac{2r^{M+2}}{(M+1)!}\frac1{1-r/(M+2)},\qquad
 q_M=q+\epsilon_M.
\]
For $M$ sufficiently large that $q_M<1$, uniformly on $0\le z\le r$,
\begin{equation}\label{eq:14double-tail}
 |F(z)-F_{J,M}(z)|\le r\left\{
 \frac{\epsilon_M}{(1-q)(1-q_M)}+
 \frac{q_M^{J+1}}{1-q_M}\right\}.
\end{equation}
Indeed $\|[z^k]H_z\|\le1/k!$ follows directly from the nested-interval
formula. The factorial-series tail gives
$\|\Delta_z-\Delta_z^{[M]}\|\le\epsilon_M$. The inverse resolvent identity bounds
the difference between $(I+\Delta_z)^{-1}$ and $(I+\Delta_z^{[M]})^{-1}$ by
$\epsilon_M/((1-q)(1-q_M))$; truncating the second inverse then gives
\eqref{eq:14double-tail}. The positive root is simple, so these bounds and
rational interval arithmetic give an effective root-isolation procedure.
For derivatives, the omitted kernel derivative has norm at most
$\sum_{k\ge M}r^k/k!$. Together with the inverse resolvent identity this
bounds every finite product in $F_a,F_z$; alternatively one can use the
local complex Cauchy estimate above. The same estimates give rational approximants to the frequency derivatives with explicit errors. The numerical intervals in Section~\ref{sec:cert} were computed from Bernstein ratios.

\section{Class 15: a characteristic determinant with Bessel kernels}
\label{sec:15bessel}
In Class 15, the restrictions on ascending and descending pairs lead to a coupled system instead of the symmetric equation used for Class 14. We reduce the eigenvalue equation to two functions of a single variable, then characterize the eigenvalue by a Fredholm determinant. This representation permits implicit differentiation with respect to the pattern weights.

Let $B=\{132,213\}$, $\mathcal H=L^2((0,1)^2)$ and $\mathcal G=L^2(0,1)\oplus L^2(0,1)$. Give $123,312,231,321$ the respective positive weights $a,b,c,d$. Thus $b$ marks $312$ and $c$ marks $231$.

The transfer operator is
\[
(Tf)(x,y)=
\begin{cases}
a\int_0^x f(t,x)\,dt+b\int_y^1 f(t,x)\,dt,&x<y,\\
c\int_y^x f(t,x)\,dt+d\int_x^1 f(t,x)\,dt,&x>y.
\end{cases}
\]
The unweighted enumeration recurrence is in \cite[Sec.~3.2, Prop.~2]{KM2005a}. For the complement of this class, \cite[Sec.~3.2]{AAM2010} gives the numerical growth rate $0.676388228094035$. The six-step bridge established in Proposition~\ref{prop:spectral} applies for all positive weights.

\subsection{Nested intervals and Bessel kernels}
For $f\in\mathcal H$ put
\[
A_f(x)=\int_0^x f(t,x)\,dt,\quad D_f(x)=\int_x^1 f(t,x)\,dt,
\quad C_0f=(A_f,D_f).
\]
Then $C_0:\mathcal H\to\mathcal G$ is bounded. For $(A,D)\in\mathcal G$, define the bounded map $E:\mathcal G\to\mathcal H$ by $E(A,D)(x,y)=aA(x)+bD(x)$ on $x<y$, and $dD(x)$ on $x>y$. Finally, put
\[
(Wf)(x,y)=
\begin{cases}-b\int_x^y f(t,x)\,dt,&x<y,\\
c\int_y^x f(t,x)\,dt,&x>y.
\end{cases}
\]
Then $T=EC_0+W$. In the $k$-fold iteration of $W$, the integration variables occupy one ordered simplex inside the interval between the original two coordinates. If $M=\max(|b|,|c|)$, this gives $\|W^k\|_{\infty\to\infty}\le M^k/k!$. Moreover $W^2:\mathcal H\to L^\infty((0,1)^2)$ is bounded, since its integral kernel is bounded. Hence $r(W)=0$ on $\mathcal H$, and
\[
\mathcal W_z=(I-zW)^{-1}
\]
exists and is entire in the parameters. For $z\ne0$, the equation $f=zTf$ is equivalent to
\[
(A,D)=zC_0\mathcal W_zE(A,D),\qquad f=z\mathcal W_zE(A,D).
\]
For $0\le v\le x\le1$ define
\begin{align*}
K_z(x,v)&=\sum_{j\ge0}\frac{(-bc z^2)^j[v(x-v)]^j}{(j!)^2},\\
L_z(x,v)&=\sum_{j\ge0}\frac{(-bc z^2)^jv^{j+1}(x-v)^j}{j!(j+1)!}.
\end{align*}
If $J_0$ denotes the Bessel function of the first kind of order zero, then
\[
K_z(x,v)=J_0\!\left(2z\sqrt{bc\,v(x-v)}\right).
\]
The series definitions avoid a choice of square root. Define operators on $L^2(0,1)$ by
\[
 (Kh)(x)=\int_0^x K_z(x,v)h(v)\,dv,\qquad
 (Lh)(x)=\int_0^x L_z(x,v)h(v)\,dv.
\]
The dependence of $K,L$ on $z,b,c$ is suppressed in the notation. Set $K^r=\mathcal JK\mathcal J$, $L^r=\mathcal JL\mathcal J$, where $(\mathcal Jh)(x)=h(1-x)$.

\begin{theorem}\label{thm:15reduction}
For $z\ne0$, a nonzero eigenfunction of $T$ with eigenvalue $1/z$ corresponds to a nonzero pair $(A,D)\in\mathcal G$ satisfying
\begin{align}
A&=azKA+bzKD-bdz^2LD,\label{eq:15pairA}\\
D&=acz^2L^rA+dzK^rD+bcz^2L^rD.\label{eq:15pairD}
\end{align}
Set
\[
V=I-azK,\qquad U=I-dzK^r-bcz^2L^r,
\qquad Q_z=abc z^3U^{-1}L^rV^{-1}(K-dzL).
\]
The operators $U,V$ are invertible for all complex parameters. The scalar function
\[
\mathcal D_{15}(z;a,b,c,d)=\det(I-Q_z)
\]
is entire in $(z,a,b,c,d)$, equals $1$ at $z=0$, and vanishes for $z\ne0$ precisely when $1/z$ is an eigenvalue of $T$. For positive weights its zero of smallest modulus is the simple positive zero $\rho=1/\lambda$.
\end{theorem}
\begin{proof}
On the upper triangle, an even iterate $W^{2j}$ has coefficient $(-bc)^j$ and ends on the upper triangle. An odd iterate has coefficient $-b(-bc)^j$ and ends on the lower triangle. Integrating the initial first coordinate from $0$ to $x$ gives the respective densities
\[
\frac{[v(x-v)]^j}{(j!)^2},\qquad
\frac{v^{j+1}(x-v)^j}{j!(j+1)!}.
\]
Reflection gives the lower-triangle densities, with odd coefficient $c(-bc)^j$. The factorial bounds justify summation under the integrals and give \eqref{eq:15pairA}--\eqref{eq:15pairD}.

Both $U$ and $V$ are the identity minus a Volterra operator with bounded kernel. The factorial bounds for iterates imply that their inverse series converge locally uniformly in all parameters. The first equation gives
\[
A=bzV^{-1}(K-dzL)D.
\]
Substitution in the second equation yields $D=Q_zD$. Moreover, $D=0$ forces $A=0$, since $V$ is invertible. Thus the elimination preserves all nonzero solutions. The factors $L^r$ and $K-dzL$ have bounded kernels on a set of finite measure and are Hilbert--Schmidt; the other factors are bounded. Hence $Q_z$ is trace class and entire in trace norm. Its determinant is therefore entire. The equivalence of the eigenvalue equations gives the assertion about its zeros. The correspondence of zeros and eigenvalues alone does not determine their multiplicities; we prove simplicity by following the resolvent through the elimination.

Define an operator on $\mathcal G$ by
\[
\mathcal M(z)=I_{\mathcal G}-zC_0\mathcal W_zE.
\]
The product identity for $I-AB$ and $I-BA$, or elementary block elimination, identifies its kernel and cokernel with those of $I-zT$, since
\[
I-zT=(I-zW)(I-z\mathcal W_zEC_0).
\]
At $\rho$ they are both one-dimensional. Let $\phi,\psi$ be positive right and left Perron eigenvectors of $T$. Define the bounded linear functional $\Psi$ on $\mathcal H$ by $\Psi(f)=\langle f,\psi\rangle$, and set $v=C_0\phi$, $\ell=\Psi E$. Then $v\ne0$, $\ell\ne0$, $\phi=\rho\mathcal W_\rho Ev$, and
\[
\Psi=\rho\Psi EC_0\mathcal W_\rho,\qquad \ell\mathcal M(\rho)=0.
\]
Since $\mathcal W'_z=\mathcal W_zW\mathcal W_z$ and $\mathcal W_z+z\mathcal W_zW\mathcal W_z=\mathcal W_z^2$, we obtain
\[
\ell\mathcal M'(\rho)v
=-\Psi EC_0\mathcal W_\rho^2Ev
=-\rho^{-2}\Psi(\phi)\ne0.
\]

For explicit Schur elimination, put $P_{15}=bz(K-dzL)$ and $H_{15}=acz^2L^r$. Then
\[
\mathcal M(z)=
\begin{pmatrix}I&0\\-H_{15}V^{-1}&I\end{pmatrix}
\begin{pmatrix}V&0\\0&U\end{pmatrix}
\begin{pmatrix}I&0\\0&I-Q_z\end{pmatrix}
\begin{pmatrix}I&-V^{-1}P_{15}\\0&I\end{pmatrix}.
\]
All exterior factors are analytic and invertible. Thus $I-Q_\rho$ has one-dimensional kernel and cokernel, and the pairing of its derivative with left and right null vectors is nonzero. Derivatives of the exterior factors vanish in this pairing.

Finally, put $\mathcal A(z)=I-Q_z$. Choose a nonzero right null vector $v_0$ and left null functional $k_0$ at $\rho$. Choose a vector $u$ and a bounded linear functional $\eta$ such that $k_0(u)\ne0$ and $\eta(v_0)\ne0$. Then the rank-one perturbation $\widetilde{\mathcal A}=\mathcal A+u\otimes\eta$ is invertible near $\rho$. Indeed, if $\widetilde{\mathcal A}(\rho)f=0$, applying $k_0$ gives $\eta(f)=0$ and then $\mathcal A(\rho)f=0$. Its kernel is spanned by $v_0$, and $\eta(v_0)\ne0$, so $f=0$. The Fredholm index is zero; hence the perturbation is invertible at $\rho$ and in a neighborhood of $\rho$. Standard trace-class determinant identities \cite{Simon2005} give
\[
\det\mathcal A(z)=\det\widetilde{\mathcal A}(z)
\bigl(1-\eta\widetilde{\mathcal A}(z)^{-1}u\bigr).
\]
The first factor is nonzero and the derivative of the second at $\rho$ is
\[
\frac{k_0\mathcal A'(\rho)v_0}{k_0(u)\eta(v_0)}\ne0.
\]
Therefore the scalar zero is simple. Perron dominance makes it the unique zero of smallest modulus.
\end{proof}

Write $\mathcal D=\mathcal D_{15}$ and denote partial derivatives by subscripts. The four limiting frequencies are
\[
L_{123}=\frac{a\,\mathcal D_a}{\rho\mathcal D_z},\quad
L_{312}=\frac{b\,\mathcal D_b}{\rho\mathcal D_z},\quad
L_{231}=\frac{c\,\mathcal D_c}{\rho\mathcal D_z},\quad
L_{321}=\frac{d\,\mathcal D_d}{\rho\mathcal D_z},
\]
evaluated at $z=\rho$ and $a=b=c=d=1$. All dependence of the kernels and resolvents is included in the partial derivatives. This characterizes the limiting frequencies through explicit one-dimensional kernels; Table~\ref{tab:main} and Section~\ref{sec:cert} give their certified values.

\section{Exact computation and reproducibility}\label{app:computation}
The weighted rank recurrence below is the finite input to the rational certificates in Section~\ref{sec:cert}. Its complete implementation is printed in Appendix~\ref{app:certcode}. The additional finite moment tables in this appendix illustrate the asymptotic theorems; their proofs do not depend on the supplementary moment files.

The numerical results in the preceding sections use finite counts of avoiding permutations and their pattern occurrences. When a new entry is appended to a permutation, only one new consecutive triple is created. It therefore suffices to retain the ranks of the last two entries, rather than the entire permutation. The recurrence below is a version of the Viennot-pyramid construction of \cite[Sec.~8]{EKP2011}; see also the rank recurrences in \cite{KM2005a}. We extend it to first and second moments of the pattern counts and use prefix sums to evaluate the transitions.

For each length $n$ and distinct ranks $(b,c)$ of the last two entries, store the count and all first moments in a vector $V_n(b,c)$. At length 2, both ordered pairs of distinct ranks have count 1 and zero moments. Delete the final rank $c$ to obtain a permutation of length $n-1$ whose last rank is $j=b-\mathbf1_{b>c}$. Its penultimate rank $i$ belongs to one of the following intervals in $[1,n-1]$. Empty intervals are omitted.
\begin{center}\begin{tabular}{clll}\toprule
 & pattern & old rank interval & old last rank\\\midrule
$b<c$ & 123 & $[1,b-1]$ & $b$\\
 & 213 & $[b+1,c-1]$ & $b$\\
 & 312 & $[c,n-1]$ & $b$\\\midrule
$b>c$ & 132 & $[1,c-1]$ & $b-1$\\
 & 231 & $[c,b-2]$ & $b-1$\\
 & 321 & $[b,n-1]$ & $b-1$\\\bottomrule\end{tabular}\end{center}
For each permitted pattern, sum the old vectors over the indicated interval, then add the count in that sum to the first-moment coordinate for the new pattern. The intervals are disjoint and exhaustive over possible old penultimate ranks. Inserting rank $c$ at the end is inverse to deletion, proving the recurrence. For each fixed $j$, prefix sums over $i$ allow the sum over any interval to be computed with a bounded number of arithmetic operations, since there are only six triple patterns. Thus a level requires $O(n^2)$ integer operations and $O(n^2)$ integer state storage, and all lengths through $N$ require $O(N^3)$ arithmetic operations. Bit complexity is larger since integers can have $O(n\log n)$ bits. The extension to mixed second moments is described in Subsection~\ref{sec:secondmoments}. Supplementary programs generate the additional moment tables and numerical comparisons described below.

For weighted counts, replace the vector update by multiplying each interval sum by the weight of its new triple. Initial counts at length two remain one. This gives precisely the $A_n$ used in Theorem~\ref{thm:bern}; forbidden weights are zero. Appendix~\ref{app:certcode} implements these updates and the coefficient-ratio comparisons using only standard-library arbitrary-precision integers and rational numbers. Direct permutation enumeration, using relative ranks of every consecutive triple, agrees on counts and all six moments for each of the 18 classes for $n=0,\ldots,8$. We computed through 100 for the five target classes and controls 1, 7, 11, 16, 17, 18. All 1111 data rows satisfy $\sum_p M_{n,p}=\max\{n-2,0\}a_n$; known enumeration formulas for 7, 10, 11, 12, 16, 17, 18 and small tabulated counts for 13--15 agree. The supplementary verification script also checks the symmetry identities and tests the Class 10 lower-bound construction. The separate recurrence of Section~\ref{sec:10} computes ascent-deficit moments through $n=2000$. The supplementary files contain the exact counts and the implementation.
\begin{center}\begin{tabular}{crrrrr}\toprule
$n$ & Class 10 & Class 12 & Class 13 & Class 14 & Class 15\\\midrule
3 &3&3&4&4&4\\
4 &6&8&11&10&11\\
5 &13&25&39&30&37\\
10&1414&79360&189540&71254&156940\\\bottomrule\end{tabular}\end{center}
\noindent The following are the direct normalized means at $n=100$ (not the limits), and estimates from the consecutive difference $e_{100,p}-e_{99,p}$. The latter removes the leading boundary correction for Classes 12--15 by Proposition~\ref{prop:spectral}.
\begin{center}\small\begin{tabular}{clrr}\toprule
Class & Pattern(s) & $e_{100,p}/100$ & Difference\\\midrule
10&213&.369004381&.397558656\\
 &231&.364006358&.396980166\\
 &321&.246989261&.205461178\\
12&132,213&.291697407&.297357633\\
 &321&.396605186&.405284735\\
13&132&.320409425&.327296617\\
 &213&.249387577&.254918448\\
 &312&.072478268&.072378170\\
 &321&.337724729&.345406765\\
14&123,321&.265866471&.271780652\\
 &132,312&.224133529&.228219348\\
15&123&.388006368&.398284358\\
 &231,312&.263842324&.269177769\\
 &321&.064308983&.063360104\\\bottomrule\end{tabular}\end{center}
At the precision of the table the Class 12 differences agree with the exact limits. For Classes 13--15, the differences at $n=99$ and $100$ agree to 15 decimal places; the rigorous intervals are in Section~\ref{sec:cert}. By contrast, the Class 10 difference still changes appreciably between these lengths, consistent with Theorem~\ref{thm:10}.
\subsection{Cyclic counts}

Fix the first rank to 1 (rotation of the cyclic word), retain the second rank $s$ and the last two ranks $(i,j)$, and count linear avoidance with these pinned ranks. The first pair at length 2 is $(1,2)$ with $s=2$. When appending rank $c\ge2$ to an old word, the old second rank is the new second rank minus $\mathbf1_{s>c}$, and $s=c$ is impossible. Apply the same disjoint rank intervals as in the linear dynamic program to the last pair, with this extra index. Closing the cycle requires checking precisely $(i,j,1)$ and $(j,1,s)$. Add their marked counts, and multiply by $n$ to undo rotation; each cyclic permutation of distinct entries has $n$ distinct rotations. Prefix sums for each retained second rank yield $O(N^4)$ integer operations and $O(N^3)$ state storage. All six first moments are computed together. The implementation was checked against independent enumeration through length 8 for each of the four classes and computed through length 24. For the determinant coefficients at $t=1$, differentiation of \eqref{eq:detrec} requires only the cyclic count and marked total. For instance, for Class 14,
\[
F(z,1)=1-\frac z6+\frac{3z^2}{560}-\frac{3011z^3}{29937600}+\cdots.
\]
Further coefficients are determined by \eqref{eq:detrec}. The numerical certificates in Section~\ref{sec:cert} were computed independently of determinant truncation.

\subsection{Exact mixed moments and convergence}\label{sec:secondmoments}
The rank recurrence extends without approximation to mixed second moments. Choose an ordering $N_1,\ldots,N_r$ of the statistics being tracked. In a rank state, let $C$ be the number of permutations, $M_i$ the total of $N_i$, and $S_{ij}$ the total of $N_iN_j$, including $i=j$. If a transition increases the statistic vector by a fixed zero-one vector $\Delta$, then its contributions are
\[
C'=C,\quad M'_i=M_i+\Delta_iC,\quad
S'_{ij}=S_{ij}+\Delta_iM_j+\Delta_jM_i+\Delta_i\Delta_jC.
\]
The same prefix sums apply separately to every component. Ascents can be included by setting their increment to $\mathbf1_{b<c}$ for a new last pair $(b,c)$ and initializing the ascending pair with one ascent. With $r$ statistics, the cost is $O(r^2N^3)$ integer operations and $O(r^2N^2)$ live integers; this does not hide the growing bit lengths.

The implementation \texttt{moments.py} was compared with independent exhaustive enumeration through $n=8$ for all four positive-radius classes. Counts and all raw first and mixed second moments agreed. Exact tables were then computed through $n=120$. The identities
$\sum_p M_p=\max\{n-2,0\}C$ and $\sum_p S_{pi}=\max\{n-2,0\}M_i$ hold at every length, with the sums over triple counts only. The finite covariance is the exact rational number $(CS_{ij}-M_iM_j)/C^2$.

The covariance expansion in Theorem~\ref{thm:clt} explains why differencing consecutive covariance matrices removes their leading constant boundary correction. The following entries use the exact difference between lengths 120 and 119. The first three limiting coefficients have analytic formulas or rational certificates. The other three rows give numerical estimates.
\begin{center}\small
\begin{tabular}{clll}\toprule
Class & Statistic & Estimated coefficient of $n$ in variance & Status\\\midrule
12 & ascents & 0.021870603413874251 & exact formula above\\
12 & 321 & 0.087482413655497003 & exact formula above\\
13 & 321 & 0.108506500975563558 & rational certificate above\\
13 & 312 & 0.049680692691428029 & numerical estimate\\
14 & 123 & 0.081938365592668339 & numerical estimate\\
15 & 321 & 0.067966702100295186 & numerical estimate\\\bottomrule
\end{tabular}
\end{center}
For Class 12 every entry of the covariance increment at length 120 differs from its exact limiting coefficient by less than $3.3\cdot10^{-24}$ in the 65-digit cross-check. The supplementary files contain the exact moment tables and covariance estimates. Separate even and odd lengths are retained in the data; the common spectral expansion applies to both subsequences.

\subsection{Class 10 deficit moments}
For this subsection let $A_n=A_n(\{123,132,312\})$ and let $H(\pi)$ be the number of ascents of $\pi$. Define $Q_n(u)=\sum_{\pi\in A_n}u^{n-2H(\pi)}$. The recurrence is
\[
 Q_0(u)=1,\qquad Q_n(u)=\mathbf1_{2\mid n}+u\sum_{i=0}^{\lfloor(n-1)/2\rfloor}
 \binom{n-i-1}{i}Q_{n-2i-1}(u),\quad n\ge1.
\]
Write $A_n^*=Q_n(1)$ and, with $D(\pi)=n-2H(\pi)$, put $M_n^*=\sum_{\pi\in A_n}D(\pi)$ and $S_n^*=\sum_{\pi\in A_n}D(\pi)^2$. For the summand indexed by $i$, put $j=n-2i-1$. Its contribution to $(A_n^*,M_n^*,S_n^*)$ is
\[
\binom{n-i-1}{i}\bigl(A_j^*,\ M_j^*+A_j^*,\ S_j^*+2M_j^*+A_j^*\bigr).
\] The even exception contributes one count and zero moments. This is an $O(N^2)$ integer-operation, $O(N)$ live-state algorithm through length $N$; these bounds count arithmetic operations and stored integers.

The accompanying Python program computed all three exact integer sequences through $n=2000$. A separate full-distribution dynamic program verifies all counts, both moments and both finite coefficient bounds (the lower bound tested as the balanced-path product) through length 130. Direct enumeration of permutations verifies the full ascent distribution through length 8. A further check uses linear extensions of finite partial orders: fix a binary ascent signature with no consecutive ascents. The signature uniquely prescribes each consecutive triple as $321$, $213$ or $231$. Impose the corresponding inequalities between entries at distances one and two. The rankings satisfying these inequalities are exactly the linear extensions of the resulting relation (and their number is zero if it has a directed cycle). Recursively placing any available minimal vertex gives a subset dynamic program for the extension count. Summing over signatures provides a check independent of the terminal-block recurrence. This method reproduces the full deficit distribution, the first two deficit moments and all three permitted triple totals through length 22; the program is supplied separately. These computations provide finite checks and numerical illustrations; Theorem~\ref{thm:10} uses only the recurrence and estimates in Section~\ref{sec:10}. Selected numerical observations are given below.
\begin{center}
\begin{tabular}{rrr}
\toprule
$n$ & $\E D_n\log n/n$ & $\operatorname{Var}(D_n)$\\\midrule
100 & 1.173467855 & 9.621907903\\
200 & 1.184504461 & 15.515710496\\
500 & 1.188125957 & 29.753712527\\
999 & 1.186860871 & 49.348281159\\
1000 & 1.186857632 & 49.384804187\\
1500 & 1.185316288 & 66.781446259\\
1999 & 1.184006758 & 82.887307614\\
2000 & 1.184004356 & 82.918636243\\\bottomrule
\end{tabular}
\end{center}
At length 2000 the scaled mean is about $1.184$, illustrating the slow approach to its limit of one. These data do not establish a central fluctuation scale or a local limit theorem for Class~10. The enumeration result is logarithmic, rather than a multiplicative asymptotic for $a_n$.

\subsection{Numerical evaluation of the one-dimensional reductions}
The accompanying numerical scripts evaluate the Class 14 kernels using shifted Legendre polynomials and the Class 15 kernels using mapped Gaussian quadrature. The projected polynomial identities and two nonunit weight tests for Class 15 are documented in the supplement. Both evaluations agree with the rational bounds in Section~\ref{sec:cert}. The supplement records the higher-precision numerical results and implementation details.

\section{Executable rational certificate verification}\label{app:certcode}
The following Python 3 listing is complete and uses only the standard library. Save it as \texttt{certify.py} and run \texttt{python3 certify.py}, without optimization because the verification uses \texttt{assert} statements. No data file, supplementary script or numerical eigenvalue solver is required. In \texttt{perron}, each permitted unmarked triple has integer weight $q$, each marked triple has weight $a$ and each forbidden triple has weight zero, with $t=a/q$. The matrix $A$ stores the previous-length counts and the matrix $S$ their prefix sums, exactly as in Appendix~\ref{app:computation}. The matrix $C$ stores the current-length weighted counts. The three-term expression for $D$ is the degree-elevation coefficient of Theorem~\ref{thm:bern}; dividing the extrema by $q$ cancels the integer scaling. The function \texttt{pop} applies Theorem~\ref{thm:popcert}. The assertions compare the computed rational intervals with the printed decimal endpoints. The last checks for Class 13 use alternating Taylor sums and elementary rational interval operations to certify the variance. The listing supplies finite computations only; the asymptotic arguments are proved in the text.
\begingroup
\renewcommand{\ttdefault}{lmtt}
\lstset{basicstyle=\fontencoding{T1}\ttfamily\footnotesize,breaklines=true,columns=fullflexible,keepspaces=true,showstringspaces=false,upquote=true,aboveskip=6pt,belowskip=6pt}
\begin{lstlisting}[language=Python]
"""Exact certificates, Python 3 standard library. No external files."""
from fractions import Fraction as F
from math import factorial
P=('123','132','213','231','312','321')

def perron(B,mark,t,levels):
    a,q=t.numerator,t.denominator
    w=[0 if p in B else a if p in mark else q for p in P]
    A=[[0]*3 for _ in range(3)]; A[1][2]=A[2][1]=1
    lower,upper=F(0),F(max(a,q),q)
    for n in range(3,max(levels)+1):
        S=[[0]*n for _ in range(n)]
        for j in range(1,n):
            for i in range(1,n): S[j][i]=S[j][i-1]+A[i][j]
        C=[[0]*(n+1) for _ in range(n+1)]
        for i in range(1,n+1):
            for j in range(1,n+1):
                if i==j: continue
                if i<j:
                    s=S[i]
                    C[i][j]=(w[0]*s[i-1]+w[2]*(s[j-1]-s[i])
                             +w[4]*(s[n-1]-s[j-1]))
                else:
                    s=S[i-1]
                    C[i][j]=(w[1]*s[j-1]+w[3]*(s[i-2]-s[j-1])
                             +w[5]*(s[n-1]-s[i-1]))
        if n in levels:
            lo,hi=None,None
            for i in range(1,n+1):
                for j in range(1,n+1):
                    if i==j: continue
                    s,u=sorted((i,j)); D=0
                    if s>1: D+=(s-1)*A[i-1][j-1]
                    if u-s>1: D+=(u-s-1)*A[i-(i==u)][j-(j==u)]
                    if n>u: D+=(n-u)*A[i][j]
                    c=C[i][j]
                    if not D:
                        assert c==0
                        continue
                    if lo is None or c*lo[1]<lo[0]*D: lo=(c,D)
                    if hi is None or c*hi[1]>hi[0]*D: hi=(c,D)
            lower=max(lower,F(lo[0],q*lo[1]))
            upper=min(upper,F(hi[0],q*hi[1]))
        A=C
    assert lower<=upper
    return lower,upper

def pop(B,mark,h,levels,l0):
    um=perron(B,mark,1-h,levels)[1]
    up=perron(B,mark,1+h,levels)[1]
    return (max(F(0),(1-h)/h*(1-um/l0)),
            min(F(1),(1+h)/h*(up/l0-1)))

def pt(x): return F(x),F(x)
def add(a,b): return a[0]+b[0],a[1]+b[1]
def sub(a,b): return a[0]-b[1],a[1]-b[0]
def mul(a,b):
    t=[x*y for x in a for y in b]; return min(t),max(t)
def inv(a):
    assert a[0]*a[1]>0
    return 1/a[1],1/a[0]
def div(a,b): return mul(a,inv(b))
def enclose(a,lo,hi):
    assert F(lo)<=a[0]<=a[1]<=F(hi), (lo,hi)
def exp_sum(x,k):
    return sum((x**i/F(factorial(i)) for i in range(k+1)),F(0))

def checks():
    B12={'123','231','312'}; B13={'123','231'}
    B14={'213','231'}; B15={'132','213'}
    h=F(1,10**14); N=(20,40,60,80,100); M=(20,40,60,80,120)
    r12=perron(B12,(),F(1),N); r13=perron(B13,(),F(1),M)
    r14=perron(B14,(),F(1),N); r15=perron(B15,(),F(1),M)
    L12=pop(B12,{'321'},h,N,r12[0])
    enclose(L12,'0.405284734569347800','0.405284734569354372')
    print('Class 12 certificate PASS',flush=True)
    x=pop(B13,{'132'},h,M,r13[0]); y=pop(B13,{'312'},h,M,r13[0])
    enclose(x,'0.327296617407085634','0.327296617407093909')
    enclose(sub(x,y),'0.254918447543674935','0.254918447543688141')
    enclose(y,'0.072378169863405767','0.072378169863410699')
    enclose(sub(pt(1),mul(pt(2),x)),'0.345406765185812183','0.345406765185828731')
    print('Class 13 certificates PASS',flush=True)
    x=mul(pt(F(1,2)),pop(B14,{'123','321'},h,N,r14[0]))
    enclose(x,'0.271780652172887817','0.271780652172892553')
    enclose(sub(pt(F(1,2)),x),'0.228219347827107447','0.228219347827112183')
    print('Class 14 certificates PASS',flush=True)
    x=pop(B15,{'123'},h,M,r15[0]); y=pop(B15,{'321'},h,M,r15[0])
    enclose(x,'0.398284357545696633','0.398284357545703104')
    enclose(mul(pt(F(1,2)),sub(sub(pt(1),x),y)),'0.269177769128319600','0.269177769128323564')
    enclose(y,'0.063360104197656238','0.063360104197657696')
    print('Class 15 certificates PASS',flush=True)
    assert perron(B14,(),F(1),(8,))==(F(43,74),F(19,30))
    assert perron(B14,(),F(1),(20,))==(
        F(104073389647,172957222116), F(167071177397,277650399502)
    )
    print('Class 14 root location PASS',flush=True)
    rho=inv(r13); assert 1<rho[0]<=rho[1]<F(3,2)
    v0=rho[0]**2/2-rho[0]; v1=rho[1]**2/2-rho[1]
    eta=exp_sum(v0,61),exp_sum(v1,60)
    L=div(sub(pt(1),eta),mul(rho,eta))
    tau=add(sub(mul(L,L),inv(rho)),div(sub(rho,pt(1)),mul(rho,mul(eta,eta))))
    enclose(tau,'0.1085065009755635576475554','0.1085065009755635576475555')
    print('Class 13 variance certificate PASS',flush=True)
    h=F(1,10**10); N=(80,)
    rows123 = [
        ('132', '0.259202148296', '0.259202148334'),
        ('213', '0.259202148296', '0.259202148334'),
        ('231', '0.131800070629', '0.131800070653'),
        ('312', '0.131800070629', '0.131800070653'),
        ('321', '0.217995562067', '0.217995562110'),
    ]
    rows132 = [
        ('123', '0.314483893674', '0.314483893727'),
        ('213', '0.109375532502', '0.109375532521'),
        ('231', '0.285792359023', '0.285792359065'),
        ('312', '0.176416826518', '0.176416826547'),
        ('321', '0.113931388200', '0.113931388224'),
    ]
    for B,rows in [({'123'},rows123),({'132'},rows132)]:
        l0=perron(B,(),F(1),N)[0]
        for p,lo,hi in rows: enclose(pop(B,{p},h,N,l0),lo,hi)
        print('Singleton',B,'certificates PASS',flush=True)
    print('ALL CERTIFICATE CHECKS PASS',flush=True)

if __name__=='__main__': checks()
\end{lstlisting}
\endgroup

\section*{AI Disclosure}
ChatGPT (OpenAI, November 2026--January 2027) was used throughout the manuscript for mathematical exploration, development and revision of proofs, programming, literature searches and writing. In particular, it contributed to the replacement argument, the rank and local limit results in Section~\ref{sec:covariance-rank}, the parity calculation in Section~\ref{sec:parity}, and the computational checks. Claude (Anthropic) was used for mathematical review and computational cross-checks. Gemini Deep Research (Google) assisted with the literature, chronology and publication policies. The author takes responsibility for the mathematics, computations, attribution and presentation.
\end{document}